\documentclass[10pt,reqno]{amsart}
\usepackage{bpam}

\title{Redirection in attribute network models}
\author[P. Deka]{Prabhanka Deka}
\address{Beijing International Center for Mathematical Research, Peking University, Beijing, China}
\email{deka@bicmr.pku.edu.cn}

\thanks{The author was supported by the National Natural Science Foundation of China (Grant No. 12595284).}


\begin{document}
\begin{abstract}
We consider heterogeneous growing network models, where each incoming vertex is assigned an attribute from a finite attribute space, and attaches to one existing parent vertex. The attachment probability depends on the affinity of their attributes, and the existing vertex's attractiveness in the current tree. The affinity of two attributes is determined by an affinity kernel on the attribute space, while the attractiveness of a vertex only depends on the tree. We consider attractiveness scores based on degree and on PageRank, and construct local redirection algorithms that sample the parent from the attachment law without having to compute the global normalization terms or PageRank scores at each arrival. Our algorithm first draws a starting vertex with probability proportional to its affinity for the incoming attribute. At each step, the algorithm accepts the current vertex, moves to its parent, or restarts with a fresh draw. We further obtain bounds on the expected numbers of draws and parent moves that are independent of the size of the tree, and characterize when one can attain the target distribution exactly without requiring restarts. 
\end{abstract}
\maketitle

\section{Introduction}\label{sec:intro}

In their seminal work, Barab\'asi and Albert~\cite{barabasi1999emergence} introduced the preferential attachment model (PAM) to explain the power-law degree distributions observed in many large networks. In this model, vertices arrive one at a time and each incoming vertex attaches to a fixed number of existing vertices chosen with probabilities proportional to their degrees. In~\cite{bollobas2001degree}, the authors gave a rigorous formulation of this model and showed that the limiting proportion of vertices of degree \(k\) decays as \(k^{-3}\) for large \(k\). Several variants of the PAM have since been studied in which the
attachment probability is proportional to a function of the degree. For instance, ~\cite{krapivsky2000connectivity} studied attachment functions of the form \(k^{\degreepower}\). For \(0<\degreepower<1\), the degree distribution has a stretched exponential tail, in contrast to the power-law tail in the linear case \(\degreepower=1\).

One feature common to the above models is that they are homogeneous, in the sense that any two vertices having the same degree are equally likely to receive the next edge, irrespective of the incoming vertex. Real-world networks, however, are rarely homogeneous in this sense. For instance, the propensity of two individuals to form a connection may depend on external factors, such as their geographic proximity and similarity in individual attributes~\cite{mcpherson2001birds,marmaros2006friendships,kossinets2009origins}.

In an early extension of the PAM, ~\cite{bianconi2001competition} assigned each vertex a fitness parameter and made the attachment probability proportional to the product of its degree and its fitness. For two vertices having the same degree, the one with the higher fitness parameter is then preferred by all incoming vertices. A more general class of models allows this preference to depend on the attributes of
both the existing vertex and the incoming vertex~\cite{jordan2013geometric,santiago2008extended}. Such models have been used to study community recovery~\cite{hajek2019community} and the effect of homophily, i.e., a preference for connections within the same group, on the representation of minorities among vertices of high degree~\cite{avin2015homophily,karimi2018homophily}. More recently, ~\cite{antunes2026attribute} obtained local weak limits for a class of attribute network models and used them to study the limiting degree and PageRank distributions for each attribute.

In this paper, we consider the following attribute network model. Start with a single vertex, called the root, with a self-loop. At each step the incoming vertex attaches to one of the existing vertices, called its parent. The attributes of the vertices are independent and identically distributed according to \(\typelaw\) on a finite attribute space \(\types\). Let \(\vertices\) denote the set of vertices present after \(\nedges\) arrivals and let \(\vertextype_{\vertex}\) be the attribute of \(\vertex\in\vertices\). Given the current tree and its attributes, an incoming vertex with attribute
\(\incomingtype\) chooses \(\vertex\) as its parent with probability
\[
 \scorelaw(\vertex)=
 \frac{\kernel(\vertextype_{\vertex},\incomingtype)\structscore(\vertex)}
      {\displaystyle\sum_{\othervertex\in\vertices}
        \kernel(\vertextype_{\othervertex},\incomingtype)\structscore(\othervertex)}.
\]
Here \(\kernel:\types\times\types\to(0,\infty)\) is a possibly asymmetric kernel measuring the affinity between the two attributes, and \(\structscore(\vertex)>0\) measures the popularity of \(\vertex\) in the current tree. We call \(\structscore(\vertex)\) the \emph{attractiveness score} of \(\vertex\). In the models studied here, affinity between two vertices depend only on their attributes, while the attractiveness score of a vertex depends only on the current tree.

We consider two choices of \(\structscore\) based on the degree \(\degree_{\vertex}\) of \(\vertex\). The first is \(\powerscore(\vertex)=\degree_{\vertex}^{\degreepower}\),
\(0\le\degreepower\le1\), as in the attribute network model in~\cite{antunes2026attribute}, with one outgoing edge per incoming vertex. This gives linear preferential attachment for \(\degreepower=1\) and sublinear preferential attachment for \(0<\degreepower<1\). The second is the affine function \(\affinescore(\vertex)=\degree_{\vertex}+\affineparameter\), \(\affineparameter>-1\). We further consider attachment based on PageRank. Directing the edges from a child to their parent, we take \(\rankscore(\vertex)=\pageat{\vertex}\), where \(\pageat{\vertex}\) is the PageRank of \(\vertex\) at time \(\nedges\) with damping factor \(\damping\in(0,1)\). 

The expression for \(\scorelaw(\vertex)\) involves a sum over all the vertices in the tree. Further, in the case of PageRank, the addition of a single edge can change the attractiveness of many existing vertices. We are interested in understanding whether one can grow a tree having the same law using only local information after an initial draw. In the homogeneous case, ~\cite{krapivsky2001organization,krapivsky2024magic} obtain linear preferential attachment by choosing an existing vertex uniformly at random and attaching either to the chosen vertex or to its parent, each with probability \(1/2\). Changing the probability of redirection to
\(1/(2+\affineparameter)\) gives the affine PAM. Similarly, ~\cite{chebolu2008pagerank} showed that starting from a uniformly chosen vertex and taking a geometric number of parent moves, truncated at the root, gives PageRank attachment. ~\cite{banerjee2024coevolving} studied growing trees obtained by allowing more general distributions for the number of moves.

In the heterogeneous setting, a natural choice for the distribution of the starting vertex is the attachment law corresponding to \(\degreepower=0\), i.e.,
\[
 \muS(\vertex)=
 \frac{\kernel(\vertextype_{\vertex},\incomingtype)}
      {\displaystyle\sum_{\othervertex\in\vertices}
        \kernel(\vertextype_{\othervertex},\incomingtype)}.
\]
This distribution depends only on the attributes and reduces to the uniform distribution in the homogeneous case. Simply replacing the uniform draw by a draw from \(\muS\) in the above algorithms does not, in general, give the desired attachment probabilities. For instance, retaining the redirection probability \(1/2\) in the linear model gives a probability of attachment to a non-root vertex \(\vertex\) proportional to
\[
  \kernel(\vertextype_{\vertex},\incomingtype)
  +\sum_{\othervertex:\,\parentmap(\othervertex)=\vertex}
       \kernel(\vertextype_{\othervertex},\incomingtype),
\]
where \(\parentmap(\othervertex)\) denotes the parent of \(\othervertex\). This expression depends on the affinities of the children of \(\vertex\), whereas the desired attachment probability is proportional to \(\kernel(\vertextype_{\vertex},\incomingtype)\degree_{\vertex}\).

We consider redirection algorithms in which each trial begins with a draw from \(\muS\). At each visited vertex, the algorithm can read its attribute and degree, and determine whether it is the root or not. The algorithm may then accept it, move to its parent, or restart with an independent draw from \(\muS\), and no \emph{global} information about the tree is required.

We construct local redirection algorithms for all three models and show that they give the prescribed conditional attachment probabilities at every arrival, and hence the same law for the entire sequence of growing trees. Moreover, for both degree-based models we need at most one parent move per trial. Only for \(0<\degreepower<1\) do we use the degree of the parent of the initial vertex. For PageRank attachment, we use the probability \(\damping\) for making a parent move like in the homogeneous model, and choose the restart probability appropriately to obtain the exact heterogeneous law. In particular, we do not need to compute any PageRank scores. For fixed model parameters, we obtain bounds on the expected number of draws and parent moves per attachment that are independent of the size of the tree.

We next study the necessity of restarts for redirection algorithms. For general bounds, we allow decisions to depend on the entire tree and all previous draws and decisions, but each move must still be from a non-root vertex to its parent. Let \(\initiallaw\) and \(\routingtarget\) be positive initial and target distributions on a fixed tree and let \(\descendantset_{\vertex}\) consist of \(\vertex\) and all its descendants. Since parent moves cannot enter \(\descendantset_{\vertex}\) from outside, a single draw can suffice only if
\(\routingtarget(\descendantset_{\vertex})\le \initiallaw(\descendantset_{\vertex})\) for every \(\vertex\). This condition is also sufficient by the characterization of stochastic domination on trees in~\cite{gabrielli2019stochastic,strassen1965existence}. More generally, we show in Corollary~\ref{cor:optimal} that the minimum expected number of restarts is
\[
 \max_{\vertex\in\vertices}
 \frac{\routingtarget(\descendantset_{\vertex})}
      {\initiallaw(\descendantset_{\vertex})}-1.
\]
The algorithm attaining this minimum need not be local.

For fixed \(\incomingtype\), we show that a single draw from \(\muS\) suffices on every tree for linear preferential attachment if and only if \(\kernel(\cdot,\incomingtype)\) is constant. The same holds for PageRank attachment, for which we also obtain a sharp uniform bound on the minimum expected number of draws in Corollary~\ref{cor:prfree}. In contrast, for every \(0<\degreepower<1\) and every positive kernel, we construct trees on which restarts are necessary regardless of the attribute assignment.

\subsection{Related work}

For linear preferential attachment on a finite metric space, ~\cite{jordan2013geometric} showed that the power-law exponent of the limiting degree distribution can vary with the location of the vertex. For sublinear attachment, ~\cite{benhamou2026sublinear} recently established almost sure convergence of the joint empirical distribution of degrees and attributes in two-community models for sufficiently small positive \(\degreepower\).

For the directed attribute network model with linear preferential attachment, ~\cite{antunes2026attribute} showed that the tail exponent of the limiting PageRank distribution is the same across attributes even when the degree exponents differ. A recent preprint~\cite{borgs2026pagerank} shows that for undirected multitype PAMs the PageRank exponent can also depend on the attribute. Both works study PageRank on networks grown by degree-based attachment. In the model studied here, the PageRank scores themselves determine the attachment probabilities.

For homogeneous sublinear attachment, the redirection algorithm of ~\cite{gabel2013sublinear} gives an attachment rate with leading term \(k^{\degreepower}\) for large degree \(k\). In that algorithm, redirection always results in attachment to the parent. Allowing for rejection after redirection gives us the exact power \(k^{\degreepower}\) for every \(k\ge1\). In~\cite{allendorf2023parallel}, the authors describes an exact algorithm for homogeneous sublinear attachment by choosing an edge uniformly at random, selecting either endpoint with equal probability, and then accept the selected vertex with probability \(k^{\degreepower-1}\), where \(k\) is its degree. Upon rejection, the algorithm restarts. This use of rejection sampling was the primary inspiration for incorporating restarts into our local redirection algorithms to obtain the prescribed attachment probabilities exactly.

A related line of work considers networks that use local redirections as their growth mechanism, and studies the properties of the resulting network. For example, in the random friend tree studied in~\cite{addarioberry2026friend}, each incoming vertex chooses an existing vertex uniformly at random and attaches to a uniformly chosen neighbor of that vertex. Variants of this model in which redirection to a leaf is preferred are studied in~\cite{hartle2026anomalous}.

\section{Definitions and notation}\label{sec:model}

\subsection{The attribute network model}

Let \(\types=\{1,\ldots,\ntypes\}\) be the finite \emph{attribute space}, \(\typelaw\) be a probability vector on \(\types\) with \(\typelaw_{\typeindex}>0\) for every \(\typeindex\in\types\), and \(\kernel:\types\times\types\to(0,\infty)\) be the \emph{affinity kernel}. 

Following \cite{gabel2013highly}, we start with a single root \(\rootvertex\) with attribute \(\vertextype_{\rootvertex} \sim \typelaw\) and one
self-loop. Denote this initial tree by \(\tree_0\). Each subsequent vertex is assigned an attribute according to
\(\typelaw\), independently of all previous attributes and attachment decisions. At time
\(\nedges\ge0\), let
\(\vertexset_{\nedges}=\{\rootvertex\}\cup[\nedges]\) be the vertex set, and let \(\nvertices:=|\vertexset_{\nedges}|=\nedges+1\),
where \([0]=\varnothing\) and \([\nedges]=\{1,\ldots,\nedges\}\) for \(\nedges\ge1\). The tree \(\tree_n\)
has \(\nedges\) non-root vertices and \(\nedges\) ordinary edges, or \(\nvertices\) edges
including the loop. The root is the oldest vertex, and the remaining vertices \(1,\ldots,\nedges\) are labeled in their order of arrival, and each non-root vertex \(\othervertex\) has a unique older parent \(\parentmap(\othervertex)\), with the convention that \(\parentmap(\rootvertex)=\rootvertex\). 

Let \(\filtration_{\nedges}\) be the sigma-algebra generated by the labeled tree and its attributes through time \(\nedges\), and let
\[
 \typefiltration_{\nedges}
 :=\sigmaalgebra(\vertextype_{\vertex}:\vertex\in\vertexset_{\nedges})
 \subseteq\filtration_{\nedges}
\]
be the sigma-algebra generated by the attributes only. Each vertex \(\vertex\in\vertices\) has a positive,
\(\filtration_{\nedges}\)-measurable attractiveness score \(\structscore(\vertex,\nedges)\)
determined before the next arrival. When \(n\) is clear from context, we drop it and write
\(\structscore(\vertex)=\structscore(\vertex,\nedges)\) for simplicity.

Given \(\tree_n\), we construct \(\tree_{n+1}\) as follows. The incoming vertex \(n+1\) arrives and is assigned attribute \(\vertextype_{n+1} \sim \typelaw\).  Given the current tree and incoming attribute \(\incomingtype\), write
\[
 \condprob(\,\cdot\,):=\prob(\,\cdot\mid\givenarrival)
\]
and let \(\condmean\) denote the corresponding expectation. For an existing vertex \(\vertex \in \vertexset_n\), write \(\weightS(\vertex)=\kernel(\vertextype_{\vertex},\incomingtype)\) for the \emph{affinity} of
\(\vertex\) for the incoming attribute \(\incomingtype\). Vertex \(\nedges+1\) chooses its
parent with probability \(\condprob(\parentmap(\nedges+1)=\vertex)=\scorelaw(\vertex\mid\filtration_{\nedges})\), where
\begin{align}
 \scorelaw(\vertex\mid\filtration_{\nedges})
   &:=\frac{\weightS(\vertex)\structscore(\vertex)}{\scoreZ},
       \label{eq:target}\\
 \scoreZ
   &:=\sum_{\othervertex\in\vertices}
       \weightS(\othervertex)\structscore(\othervertex).
       \label{eq:normalizer}
\end{align}
In Sections~\ref{sec:construction} and~\ref{sec:page}, we specialize this model to degree-based and PageRank-based attractiveness scores, respectively. We omit the conditioning when it is clear and write
\(\scorelaw(\scoreset)=\sum_{\vertex\in\scoreset}\scorelaw(\vertex)\) for \(\scoreset\subseteq\vertices\). 

Write \(\degree_{\vertex}(\nedges)\) for the degree of \(\vertex\), counting the root loop twice, and omit \(\nedges\) on a fixed tree. Thus \(\degree_{\rootvertex}(0)=2\) and \(\sum_{\vertex\in\vertices}\degree_{\vertex}(\nedges)=2\nvertices\). Define the children of \(\vertex\) to be
\[
 \redirectstarts_{\vertex}:=\{\othervertex\in\vertices:\parentmap(\othervertex)=\vertex\}.
\] 
Due to our root loop convention, we have that \(\redirectcount_{\vertex}:=|\redirectstarts_{\vertex}|=\degree_{\vertex}-1\) for all \(\vertex\in\vertices\). Given \(\vertex \in \vertices\), let \(\descendantset_{\vertex}\) denote the vertex set of the descendant subtree rooted at \(\vertex\), including \(\vertex\) itself. In particular, \(\descendantset_{\rootvertex}=\vertices\). Throughout this paper, we will identify the descendant subtree rooted at \(\vertex\) with its vertex set \(\descendantset_{\vertex}\). For any \(\othervertex \in \descendantset_{\vertex}\), we say that \(\othervertex\) is a descendant of \(\vertex\) and \(\vertex\) is an ancestor of \(\othervertex\).

Given the kernel \(\kernel\) and an attribute \( s \in \types\), define
\[
 \kernelmax_{\incomingtype}:=\max_{\typeindex}\kernel(\typeindex,\incomingtype),
 \quad
 \kernelmin_{\incomingtype}:=\min_{\typeindex}\kernel(\typeindex,\incomingtype),
 \quad
 \kernelratio_{\incomingtype}:=
 \frac{\kernelmax_{\incomingtype}}{\kernelmin_{\incomingtype}}.
\]

We say a labeled tree is \emph{admissible} if it can arise as \(\tree_{\nedges}\) with positive probability. Since \(\typelaw\), \(\kernel\), and the affinity and attractiveness scores are strictly positive, any assignment of attributes and vertex labels where each non-root vertex has an older parent is \emph{admissible}.

\subsection{Initial sampling and redirection}

Fix the current tree and the attribute \(\incomingtype\) of the incoming vertex. Our redirection algorithms proceed in trials until a vertex is accepted. Each trial begins with an independent draw of a starting vertex \(\startvertex\) from the distribution
\begin{equation}\label{eq:start}
 \muS(\vertex):=\lawfor{1}(\vertex)=\frac{\weightS(\vertex)}{\totalS},
\end{equation}
where \(\totalS=\sum_{\othervertex\in\vertices}\weightS(\othervertex)\) is the \emph{total affinity}. This corresponds to the attachment law in \eqref{eq:target} with the constant attractiveness score \(\structscore \equiv 1\). We call this \emph{affinity-weighted uniform attachment}, where the starting vertex is selected with probability proportional to its affinity for the incoming attribute. In particular, vertices having the same attribute are equally likely to be chosen as the starting vertex. The \(\ntypes\) laws \(\muS\) are \(\typefiltration_{\nedges}\)-measurable and \emph{topology independent}, i.e., rearranging the edges while keeping labels and attributes fixed does not change it. 

For any score \(\structscore\), the target probability distribution in
\eqref{eq:target} can be rewritten as
\[
 \scorelaw(\vertex)
 =\frac{\muS(\vertex)\structscore(\vertex)}
        {\sum_{\othervertex\in\vertices}\muS(\othervertex)\structscore(\othervertex)}.
\]

At each visited vertex, a \emph{local redirection algorithm} may then accept it, move to its parent if it is not the root, or restart. A restart ends the current trial and the next trial begins from a new draw from \(\muS\), independent of all previous draws and decisions. The tree and the incoming attribute remain fixed until a vertex is accepted. The algorithm may read the vertex's attribute and degree, and determine whether it is the root. The algorithm may also use the label and attribute of the incoming vertex and the model parameters, and may retain attributes encountered during a trial.

If the algorithm accepts \(\vertex\), the incoming vertex attaches to \(\vertex\) and the algorithm terminates. The chosen parent's degree then increases by one, and the incoming vertex has degree one.
Let \(\trialcount\) count the number of trials until acceptance, so the algorithm makes \(\trialcount\) draws from the initial distribution, and \(\trialcount-1\) restarts. Let
\(\movecount\) count all moves from a non-root vertex to its parent, including those in trials resulting in a restart. A \emph{single-start algorithm} is a redirection algorithm that does not allow restarts, i.e., \(\trialcount = 1\).


For the impossibility and optimality results in Section~\ref{sec:transport}, we allow a redirection algorithm to inspect the full tree and retain the entire history of its decisions. Between draws, it can still move only from a non-root vertex to its parent. In both settings, given \(\filtration_{\nedges}\) and the incoming attribute \(\incomingtype\), each requested draw has law \(\muS\) independently of all past decisions and draws. All algorithms must terminate almost surely.

\section{Degree based attachment}\label{sec:construction}

This section covers local redirection algorithms for attribute network models governed by degree-based attractiveness scores. The first model considers attractiveness scores given by sublinear powers of the degree, i.e., \(\powerscore(\vertex) = \degree_{\vertex}^{\degreepower}\) for some \(\degreepower \ge 0\), while the second considers attractiveness scores given by affine transformations of the degree, i.e., \(\affinescore(\vertex)=\degree_{\vertex}+\affineparameter\), where \(\affineparameter>-1\). These models are extensions of the homogeneous sublinear preferential attachment models and linear preferential attachment models with additive fitness to the heterogeneous setting of attribute network models. 

\subsection{Powers of degree}

For \(\degreepower\ge0\), take \(\powerscore(\vertex)=\degree_{\vertex}^{\degreepower}\) in
\eqref{eq:target}--\eqref{eq:normalizer}. Write \(\powerlaw=\lawfor{\powerscore}\) and
\(\normalizer_{\incomingtype,\degreepower}=\normalizerfor{\powerscore}\), so
\begin{equation}\label{eq:powerlaw}
 \powerlaw(\vertex\mid\filtration_{\nedges})
 =\frac{\weightS(\vertex)\degree_{\vertex}^{\degreepower}}{\normalizer_{\incomingtype,\degreepower}},
 \qquad
 \normalizer_{\incomingtype,\degreepower}=\sum_{\othervertex\in\vertices}
 \weightS(\othervertex)\degree_{\othervertex}^{\degreepower}. 
\end{equation}

For \(0\le\degreepower\le1\), define \(\degreeincrement_{\degreepower}\) by
\begin{equation}\label{eq:increment}
 \degreeincrement_{\degreepower}(\vertex)=
 \begin{cases}
 (\degree_{\vertex}^{\degreepower}-1)/(\degree_{\vertex}-1),
     &\degree_{\vertex}\ge2,\\
 0,&\degree_{\vertex}=1.
 \end{cases}
\end{equation}
Using \(\redirectcount_{\vertex}=\degree_{\vertex}-1\), we obtain for every vertex
\begin{equation}\label{eq:decomposition}
 1+\redirectcount_{\vertex}\degreeincrement_{\degreepower}(\vertex)
       =\degree_{\vertex}^{\degreepower}.
\end{equation}
In \eqref{eq:decomposition}, one can intuitively think of the term \(1\) as corresponding to direct acceptance
and \(\redirectcount_{\vertex}\degreeincrement_{\degreepower}(\vertex)\) as corresponding to acceptance
after redirection. Set
\begin{equation}\label{eq:envelope}
 \incrementbound_{\degreepower}=2^{\degreepower}-1,
\end{equation}
and define the probability of direct acceptance by
\begin{equation}\label{eq:selfprob}
 \powerself=
 \frac{1}{1+\kernelratio_{\incomingtype}
                  \incrementbound_{\degreepower}}.
\end{equation}
For \(0<\degreepower\le1\), our local redirection algorithm proceeds as follows.

\begin{redirectionrule}\label{alg:power}
\begin{trialsteps}
\item Draw \(\startvertex\) from \(\muS\).
\item With probability \(\powerself\), accept \(\startvertex\).
\item Otherwise, set \(\parentvertex=\parentmap(\startvertex)\)
  and accept \(\parentvertex\) with probability
\begin{equation}\label{eq:parentaccept}
 \powertest(\startvertex,\parentvertex)
 =\frac{\weightS(\parentvertex)}{\ratioS\weightS(\startvertex)}
   \frac{\degreeincrement_{\degreepower}(\parentvertex)}
        {\incrementbound_{\degreepower}}.
\end{equation}
On rejection, restart at step~1.
\end{trialsteps}
\end{redirectionrule}

If \(\degreepower=0\), then \(\powerlaw(\cdot\mid\filtration_{\nedges})=\muS\) and
\(\incrementbound_{\degreepower}=0\). Step~2 accepts the starting vertex with probability one, and we recover the affinity-weighted uniform attachment model.

Note that in step 2, the redirection probability \(1-\powerself\) does not depend on any degrees for all \(0 < \degreepower \le 1\). For \(0<\degreepower<1\), Algorithm~\ref{alg:power} uses the degree of the parent vertex \(\parentvertex\) for the acceptance decision in step 3. At \(\degreepower=1\), both \(\degreeincrement_{\degreepower}\) and \(\incrementbound_{\degreepower}\) are equal to 1, and the acceptance probability \(\powertest\) depends only on the affinity kernel, which is consistent with
classical redirection for homogeneous linear preferential attachment
\cite{krapivsky2001organization}.

The following lemma obtains a uniform bound on \(\degreeincrement_{\degreepower}(\vertex)\) over all vertices \(\vertex\in\vertexset_n\) that is independent of \(n\) and \(\tree_n\).

\begin{lemma}\label{lem:envelope}
For every vertex \(\vertex \in \vertexset_n\) and \(0\le\degreepower\le1\),
\(0\le\degreeincrement_{\degreepower}(\vertex)\le\incrementbound_{\degreepower}\).
\end{lemma}
\begin{proof}
If \(\degree_{\vertex}=1\), then \(\degreeincrement_{\degreepower}(\vertex)=0\)
by \eqref{eq:increment}. Suppose \(\degree_{\vertex}\ge2\). Since
\(x\mapsto x^{\degreepower}\) is nondecreasing on \([1,\infty)\),
\(\degreeincrement_{\degreepower}(\vertex)\ge0\).
Put \(\lambda=1/(\degree_{\vertex}-1)\in(0,1]\). Then
\(2=(1-\lambda)\cdot1+\lambda\degree_{\vertex}\), so concavity of
\(x\mapsto x^{\degreepower}\) gives
\[
 2^{\degreepower}\ge(1-\lambda)+\lambda\degree_{\vertex}^{\degreepower}
 =1+\degreeincrement_{\degreepower}(\vertex),
\]
which gives the upper bound.
\end{proof}

For \(0<\degreepower\le1\), \(\incrementbound_{\degreepower}>0\).
Since \(\weightS(\parentvertex)\le\ratioS\weightS(\startvertex)\) by definition,
Lemma~\ref{lem:envelope} shows that both factors in \eqref{eq:parentaccept} lie in \([0,1]\).

\begin{theorem}\label{thm:local}
Fix \(\nedges\ge1\), an admissible tree \(\tree_{\nedges}\), an incoming attribute \(\incomingtype\), and \(0<\degreepower\le1\). Under \(\condprob\), the vertex accepted by Algorithm~\ref{alg:power} has law \(\powerlaw(\cdot\mid\filtration_{\nedges})\). Applying this algorithm at each arrival reproduces the law of the growing tree with attachment probabilities~\eqref{eq:powerlaw}.

\resultcontinuation Further, the number of trials until acceptance, \(\trialcount\), is a geometric random variable with success probability
\begin{equation}\label{eq:success}
 \powersuccess=
 \frac{\powerself\normalizer_{\incomingtype,\degreepower}}
      {\attributetotal_{\incomingtype}}.
\end{equation}
\end{theorem}
\begin{proof}
Under \(\condprob\), the current tree and the incoming attribute \(\incomingtype\) are fixed.
Let \(\trialoutcome\) denote the outcome of one trial: \(\trialoutcome=\vertex\) if the trial
accepts \(\vertex\), and \(\trialoutcome=\trialreject\) if it requests a restart. Let
\(\redirectevent\) be the event that step~2 does not accept the starting vertex. Given
\(\startvertex=\othervertex\), the probability of redirection and acceptance is
\begin{align*}
 \parentprob(\othervertex)
 &:=\condprob(\redirectevent,\,\trialoutcome=\parentmap(\othervertex)\mid\startvertex=\othervertex)\\
 &=\condprob(\redirectevent\mid\startvertex=\othervertex)
   \condprob(\trialoutcome=\parentmap(\othervertex)\mid\redirectevent,\startvertex=\othervertex)\\
 &=(1-\powerself)\powertest(\othervertex,\parentmap(\othervertex))\\
 &=\powerself
   \frac{\weight_{\incomingtype}(\parentmap(\othervertex))}{\weight_{\incomingtype}(\othervertex)}
   \degreeincrement_{\degreepower}(\parentmap(\othervertex)),
\end{align*}
where the last equality holds since 
\(1-\powerself=\powerself\kernelratio_{\incomingtype}\incrementbound_{\degreepower}\)
by \eqref{eq:selfprob}. A trial accepts \(\vertex\) either directly from \(\vertex\) or by
redirection from \(\othervertex\in\redirectstarts_{\vertex}\). 
For each child \(\othervertex \in \redirectstarts_{\vertex}\), the probability of starting at \(\othervertex\) and accepting \(\vertex\) by redirection is given by 
\[
 \muS(\othervertex)\parentprob(\othervertex)
 =\frac{\weightS(\othervertex)}{\totalS}\,
   \powerself\frac{\weightS(\vertex)}{\weightS(\othervertex)}
   \degreeincrement_{\degreepower}(\vertex)
 =\frac{\powerself\weightS(\vertex)}{\totalS}
   \degreeincrement_{\degreepower}(\vertex).
\]
This expression is the same for all \(\redirectcount_{\vertex}\) children.
Adding the probability of direct acceptance at \(\vertex\) and using \eqref{eq:decomposition},
we obtain
\begin{align}
 \trialprob(\vertex)&:=\condprob(\trialoutcome=\vertex)\notag\\
 &=\powerself\initiallaw_{\incomingtype}(\vertex)
 +\sum_{\othervertex\in\redirectstarts_{\vertex}}
       \initiallaw_{\incomingtype}(\othervertex)\parentprob(\othervertex)
       \notag\\
 &=\frac{\powerself\weight_{\incomingtype}(\vertex)}{\attributetotal_{\incomingtype}}
       [1+\redirectcount_{\vertex}\degreeincrement_{\degreepower}(\vertex)]\notag\\
 &=\frac{\powerself\weight_{\incomingtype}(\vertex)\degree_{\vertex}^{\degreepower}}
        {\attributetotal_{\incomingtype}}
 \label{eq:acceptedmass}
\end{align}
for all \(\vertex \in \vertexset_n\). Since a successful trial accepts exactly one vertex, summing \eqref{eq:acceptedmass}
and using \eqref{eq:normalizer} gives
\[
 \condprob(\trialoutcome\ne\trialreject)
 =\sum_{\vertex\in\vertexset_{\nedges}}\trialprob(\vertex)
 =\frac{\powerself\normalizer_{\incomingtype,\degreepower}}
        {\attributetotal_{\incomingtype}}
 =\powersuccess>0.
\]
This proves \eqref{eq:success}. A trial restarts with probability
\(1-\powersuccess\). Since \(\{\trialoutcome=\vertex\}\subseteq\{\trialoutcome\ne\trialreject\}\), conditioning on success gives
\begin{align*}
 \condprob(\trialoutcome=\vertex\mid\trialoutcome\ne\trialreject)
 &=\frac{\trialprob(\vertex)}{\powersuccess}
 =\frac{\weight_{\incomingtype}(\vertex)\degree_{\vertex}^{\degreepower}}
        {\normalizer_{\incomingtype,\degreepower}}\\
 &=\powerlaw(\vertex\mid\filtration_{\nedges}).
\end{align*}

Under \(\condprob\), the potential trials are independent and identically distributed. Write
\(\trialoutcome_1,\trialoutcome_2,\ldots\) for their outcomes and let
\[
 \trialcount=\inf\{\trialindex\ge1:\trialoutcome_{\trialindex}\ne\trialreject\},
 \qquad \inf\varnothing=\infty.
\]
Vertex \(\vertex\) is accepted during trial \(\trialindex\) exactly when the first \(\trialindex-1\) trials end in restarts, and trial \(\trialindex\) accepts \(\vertex\). Hence, for \(\trialindex\ge1\),
\[
 \condprob(\trialcount=\trialindex,\trialoutcome_{\trialindex}=\vertex)
 =(1-\powersuccess)^{\trialindex-1}\trialprob(\vertex).
\]
Summing over vertices gives
\(\condprob(\trialcount=\trialindex)=(1-\powersuccess)^{\trialindex-1}\powersuccess\).
Thus \(\trialcount\) is geometric with parameter \(\powersuccess\), and
\(\condprob(\trialcount>\trialindex)=(1-\powersuccess)^{\trialindex}\to0\)
proves almost sure termination. Summing over \(\trialindex\) gives
\begin{align*}
 \condprob(\trialoutcome_{\trialcount}=\vertex)
 &=\sum_{\trialindex\ge1}(1-\powersuccess)^{\trialindex-1}\trialprob(\vertex)\\
 &=\frac{\trialprob(\vertex)}{\powersuccess}
 =\powerlaw(\vertex\mid\filtration_{\nedges}).
\end{align*}
The incoming attribute \(\vertextype_{\nedges+1}\) is independent of \(\filtration_{\nedges}\). Thus,
\[
 \prob(\vertextype_{\nedges+1}=\incomingtype,\,
       \parentmap(\nedges+1)=\vertex\mid\filtration_{\nedges})
 =\typelaw_{\incomingtype}\powerlaw(\vertex\mid\filtration_{\nedges}).
\]
Since this equality holds at each \(n \ge 1\), we conclude that using Algorithm~\ref{alg:power} at each arrival reproduces the law~\eqref{eq:powerlaw} for the entire tree. 
\end{proof}

Each trial of Algorithm~A requires at most one parent move. Using the geometric distribution of \(\trialcount\) established in Theorem~3.2, we next obtain explicit expressions for the expected numbers of draws from \(\muS\) and parent moves per attachment, together with upper bounds that are independent of the size of the tree.

\begin{corollary}\label{cor:sublinear}
On every admissible tree with \(\nedges\ge1\), for \(0 < \degreepower\le1\), the expected
number of draws in Algorithm~\ref{alg:power} satisfies
\begin{equation}\label{eq:cost}
 \condmean\trialcount=
 (1+\ratioS\incrementbound_{\degreepower})
 \frac{\totalS}{\normalizer_{\incomingtype,\degreepower}}
 \le1+\ratioS\incrementbound_{\degreepower}.
\end{equation}
The expected numbers of restarts and parent moves satisfy
\begin{align}
 \condmean(\trialcount-1)&\le\ratioS(2^{\degreepower}-1),\label{eq:uniformcost}\\
 \condmean\movecount&=\ratioS\incrementbound_{\degreepower}
 \frac{\totalS-\weightS(\rootvertex)}{\normalizer_{\incomingtype,\degreepower}}
 \le\ratioS(2^{\degreepower}-1).\label{eq:movecost}
\end{align}
\end{corollary}
\begin{proof}
The geometric law in Theorem~\ref{thm:local} gives
\[
 \condmean\trialcount
 =\frac{1}{\powersuccess}
 =\frac{\totalS}{\powerself\normalizer_{\incomingtype,\degreepower}}.
\]
Since \(\degree_{\vertex}^{\degreepower}\ge1\) for every \(\vertex\),
\(\normalizer_{\incomingtype,\degreepower}\ge\totalS\). Substituting
\eqref{eq:selfprob} immediately gives \eqref{eq:cost}. Subtracting one and using
\eqref{eq:envelope} proves \eqref{eq:uniformcost}.

Let \(\moveindicator_{\trialindex}\) indicate a move in potential trial \(\trialindex\). A move
occurs exactly when the starting vertex is not the root and step~2 does not accept it. Hence
\[
 \condmean\moveindicator_{\trialindex}
 =(1-\powerself)[1-\muS(\rootvertex)].
\]
Counting the successful trial as well as all earlier trials gives
\[
 \movecount=\sum_{\trialindex\ge1}\indicator_{\{\trialcount\ge\trialindex\}}\moveindicator_{\trialindex},
 \qquad
 \trialcount=\sum_{\trialindex\ge1}\indicator_{\{\trialcount\ge\trialindex\}}.
\]
The event \(\{\trialcount\ge\trialindex\}\) occurs exactly when the first
\(\trialindex-1\) trials fail. It is therefore independent of \(\moveindicator_{\trialindex}\)
under \(\condprob\). Since all summands are nonnegative, interchanging the sum and expectation, and using this independence, gives
\begin{align*}
 \condmean\movecount
 &=\sum_{\trialindex\ge1}
 \condmean\big[\indicator_{\{\trialcount\ge\trialindex\}}\moveindicator_{\trialindex}\big]\\
 &=\sum_{\trialindex\ge1}\condprob(\trialcount\ge\trialindex)\condmean\moveindicator_{\trialindex}\\
 &=(1-\powerself)[1-\muS(\rootvertex)]\,\condmean\trialcount.
\end{align*}
Substituting \eqref{eq:start}, \eqref{eq:selfprob}, and \eqref{eq:cost} gives
\[
 \condmean\movecount
 =(1-\powerself)\frac{\totalS-\weightS(\rootvertex)}{\totalS}
   \frac{\totalS}{\powerself\normalizer_{\incomingtype,\degreepower}}
 =\ratioS\incrementbound_{\degreepower}
 \frac{\totalS-\weightS(\rootvertex)}
      {\normalizer_{\incomingtype,\degreepower}}.
\]
Since \(\totalS-\weightS(\rootvertex)\le\totalS\le\normalizer_{\incomingtype,\degreepower}\),
\eqref{eq:envelope} gives the desired bound~\eqref{eq:movecost}.
\end{proof}

The expected numbers of restarts and moves both tend to zero uniformly in tree size as
\(\degreepower\downarrow0\), and at \(\degreepower=0\) the first draw is always accepted.

\subsection{Affine transformations of degree}

Next, we consider the attribute network model with attractiveness scores given by an affine transformation of the degree,
\[
 \affinescore(\vertex)=\degree_{\vertex}+\affineparameter,
 \qquad \affineparameter>-1.
\]
The lower bound on \(\affineparameter\) makes the score positive for all vertices. In the homogeneous setting, this is the preferential attachment model with additive fitness introduced in~\cite{ergun2002growing}. Write
\(\affinelaw=\lawfor{\affinescore}\) and \(\affineZ=\normalizerfor{\affinescore}\). Then
\begin{align*}
 \affinelaw(\vertex\mid\filtration_{\nedges})
 &=\frac{\weightS(\vertex)(\degree_{\vertex}+\affineparameter)}{\affineZ},\\
 \affineZ&=\sum_{\othervertex\in\vertices}
 \weightS(\othervertex)(\degree_{\othervertex}+\affineparameter)
 =\normalizer_{\incomingtype,1}+\affineparameter\totalS.
\end{align*}
At \(\affineparameter=0\) this gives linear preferential attachment. Dividing the
numerator and denominator by \(\affineparameter>0\) shows that, on a fixed tree,
\(\affinelaw(\cdot\mid\filtration_{\nedges})\to\muS\) as \(\affineparameter\to\infty\).

A modification of Algorithm~\ref{alg:power} also samples growing trees with the affine attachment law. Fix \(0 < \redirectprob < 1\). After drawing \(\startvertex \sim \muS\), accept \(\startvertex\) with probability \(1-\redirectprob\), otherwise set \(\parentvertex=\parentmap(\startvertex)\). Accept \(\parentvertex\) with probability \(\weightS(\parentvertex)/(\ratioS\weightS(\startvertex))\) and restart otherwise. For each \(\othervertex\in\redirectstarts_{\vertex}\), the probability of drawing \(\othervertex\) and accepting \(\vertex\) by redirection is
\[
 \muS(\othervertex)\redirectprob
 \frac{\weightS(\vertex)}{\ratioS\weightS(\othervertex)}
 =\frac{\redirectprob}{\ratioS}\muS(\vertex).
\]
Adding the probability of direct acceptance gives the probability of accepting \(\vertex\) in one trial as
\[
 \muS(\vertex)\left[(1-\redirectprob)+
               \frac{\redirectprob}{\ratioS}\redirectcount_{\vertex}\right].
\]
To make the expression in brackets proportional to
\(\degree_{\vertex}+\affineparameter=(1+\affineparameter)+\redirectcount_{\vertex}\),
we set \(1-\redirectprob=(1+\affineparameter)\redirectprob/\ratioS\). This gives
\[
 \affineredirect=\frac{\ratioS}{1+\affineparameter+\ratioS},
 \qquad \affineself=1-\affineredirect.
\]
Varying \(\affineparameter\) changes the probability of redirection, while the acceptance probability is independent of \(\affineparameter\).

\begin{redirectionrule}\label{alg:affine}
\begin{trialsteps}
\item Draw \(\startvertex\) from \(\muS\).
\item Accept \(\startvertex\) with probability \(\affineself\).
\item Otherwise, set \(\parentvertex=\parentmap(\startvertex)\)
  and accept \(\parentvertex\) with probability
\begin{equation}\label{eq:affineaccept}
 \affinetest(\startvertex,\parentvertex)
 =\frac{\weightS(\parentvertex)}{\ratioS\weightS(\startvertex)}.
\end{equation}
On rejection, restart at step~1.
\end{trialsteps}
\end{redirectionrule}

\begin{corollary}\label{cor:affine}
Fix \(\nedges\ge1\), an admissible tree \(\tree_{\nedges}\), an incoming
attribute \(\incomingtype\), and \(\affineparameter>-1\).
Under \(\condprob\), the vertex accepted by Algorithm~\ref{alg:affine}
has law \(\affinelaw(\cdot\mid\filtration_{\nedges})\).
Further, the expected numbers of restarts and parent moves satisfy
\[
 \condmean(\trialcount-1)\le\frac{\ratioS}{1+\affineparameter},
 \qquad
 \condmean\movecount\le\frac{\ratioS}{1+\affineparameter}.
\]
\end{corollary}
\begin{proof}
Since \(\affineparameter>-1\), we have \(0<\affineredirect<1\), and \( 0\le \affinetest \le 1\) since
\(\weightS(\parentvertex)\le\ratioS\weightS(\startvertex)\). Let \(\trialoutcome\) denote the outcome
of one trial as in the proof of Theorem~\ref{thm:local}. Since direct acceptance and acceptance after redirection are disjoint events, we get
\begin{align*}
 \condprob(\trialoutcome=\vertex)
 &=\frac{\weightS(\vertex)}{\totalS}
 \left(\affineself+\frac{\affineredirect}{\ratioS}\redirectcount_{\vertex}\right)\\
 &=\frac{\weightS(\vertex)(\degree_{\vertex}+\affineparameter)}
             {\totalS(1+\affineparameter+\ratioS)}.
\end{align*}
Summing over \(\vertex\) gives the success probability
\[
 \affinesuccess
 =\frac{\affineZ}{\totalS(1+\affineparameter+\ratioS)}>0.
\]
The potential trials are independent and identically distributed under
\(\condprob\). Summing over the index of the first successful trial gives
\[
 \condprob(\trialoutcome_{\trialcount}=\vertex)
 =\frac{\condprob(\trialoutcome=\vertex)}{\affinesuccess}
 =\affinelaw(\vertex\mid\filtration_{\nedges}),
\]
where the number of trials \(\trialcount\) is a geometric random variable with mean
\[
 \condmean\trialcount=\frac{1}{\affinesuccess}
 =\frac{(1+\affineparameter+\ratioS)\totalS}{\affineZ}.
\]
A potential trial makes a move with probability
\(\affineredirect[1-\muS(\rootvertex)]\).
As in the proof of Corollary~\ref{cor:sublinear},
\begin{align*}
 \condmean\movecount
 &=\affineredirect[1-\muS(\rootvertex)]\,\condmean\trialcount\\
 &=\ratioS\frac{\totalS-\weightS(\rootvertex)}{\affineZ}.
\end{align*}
Since \(\degree_{\vertex}\ge1\), we have
\(\affineZ\ge(1+\affineparameter)\totalS\). Hence
\[
 \condmean(\trialcount-1)\le
 \frac{1+\affineparameter+\ratioS}{1+\affineparameter}-1
 =\frac{\ratioS}{1+\affineparameter},
 \qquad
 \condmean\movecount\le\frac{\ratioS\totalS}{\affineZ}
 \le\frac{\ratioS}{1+\affineparameter}.
 \qedhere
\]
\end{proof}

\begin{remark}
Algorithm~\ref{alg:affine} with \(\affineparameter=0\) coincides step by step with
Algorithm~\ref{alg:power} with \(\degreepower=1\). For each \(\nedges\), both draw \(\startvertex\sim\muS\) and accept it with probability \(1/(1+\ratioS)\). Otherwise, both redirect to the parent \(\parentvertex=\parentmap(\startvertex)\). Since \(\startvertex\in\redirectstarts_{\parentvertex}\), we have \(\degree_{\parentvertex}=1+\redirectcount_{\parentvertex}\ge2\) and hence \(\degreeincrement_1(\parentvertex)=\incrementbound_1=1\). Thus both algorithms use the same redirection and restart probabilities, and result in the same network growth mechanism.

For \(\ratioS=1\) and \(\nedges\ge1\), the starting vertex is chosen uniformly, and the acceptance probability in step 3 is equal to 1. This is the classical redirection algorithm with
\(\homredirect=1/(2+\affineparameter)\)
\cite{krapivsky2001organization,krapivsky2024magic}.
Under our loop convention, \(\redirectcount_{\vertex}=\degree_{\vertex}-1\) also at the
root, so
\[
 \nvertices\affinelaw(\vertex)
 =(1-\homredirect)+\homredirect(\degree_{\vertex}-1)
 =\frac{\degree_{\vertex}+\affineparameter}{2+\affineparameter}.
\]
\end{remark}

\section{PageRank attachment}\label{sec:page}

In this section, we consider growing heterogeneous networks where the attractiveness of a vertex is measured by its PageRank score. Unlike the degree-based attachment models where new arrivals only change the attractiveness score of the vertex it attaches to, a new arrival in the PageRank based attachment model can change the attractiveness of multiple vertices in the network. Thus local algorithms which avoid the need to directly calculate the attractiveness scores at each step are particularly appealing.

\subsection{PageRank scores and the attachment law}\label{sec:prgrowth}

In this section, we consider our networks to be directed, with each edge directed from a child to its parent. For \(\othervertex,\vertex\in\vertices\), set
\[
 \parentN(\othervertex,\vertex)=\indicator_{\{\vertex=\parentmap(\othervertex)\}}.
\]
We use \emph{parent walk} to refer to the Markov chain with transition matrix \(\parentN\). This walk moves from each non-root vertex to its parent, and remains at the root once it arrives there.

Fix a \emph{damping factor} \(0<\damping<1\). Write \(\onescolumn\) for the column of \(\nvertices=\nedges+1\) ones and \(\identitymatrix\) for the \(\nvertices\times\nvertices\) identity matrix. The PageRank scores \(\pagevec=(\pageat{\vertex})_{\vertex\in\vertices}\) is the solution to the system of equations given by
\begin{equation}\label{eq:page}
 \pagevec=\frac{1-\damping}{\nvertices}\onescolumn^\top
           +\damping\pagevec\parentN.
\end{equation}
We suppress the dependence of \(\pageat{\vertex}\) on the fixed damping factor \(\damping\). Since \(\parentN\) is row-stochastic and \(0<\damping<1\), \(\identitymatrix-\damping\parentN\) is invertible, and
\eqref{eq:page} has the unique solution 
\begin{equation}\label{eq:score}
 \pagevec=\frac{1}{\nvertices}\onescolumn^\top\walkend,
 \qquad
 \walkend=(1-\damping)(\identitymatrix-\damping\parentN)^{-1}
 =(1-\damping)\sum_{\sourceindex\ge0}
 \damping^{\sourceindex}\parentN^{\sourceindex}.
\end{equation}
The coefficients \((1-\damping)\damping^{\sourceindex}\) sum to one. Thus \(\walkend\) is row-stochastic and \(\pagevec\) is a probability vector. The term \(\sourceindex=0\) gives \(\pageat{\vertex}\ge(1-\damping)/\nvertices\). Since \(\pagevec\onescolumn=1\), \eqref{eq:page} is the stationarity equation for the transition probability matrix \(\damping\parentN+(1-\damping)\onescolumn\onescolumn^\top/\nvertices\).
We use \emph{PageRank walk} to refer to the Markov chain with this transition probability matrix. At each step this walk follows \(\parentN\) with probability \(\damping\) and otherwise jumps to a uniformly chosen vertex.

Write \(\treeDist(\othervertex,\vertex)\) for the length of the unique path between the two vertices in the underlying tree, and put \(\haltfactor(\rootvertex)=1\) and \(\haltfactor(\vertex)=1-\damping\) for \(\vertex\ne\rootvertex\). For a vertex \(\othervertex\), we also define its \emph{depth} to be \(\depth(\othervertex)=\treeDist(\othervertex,\rootvertex)\). If \(\othervertex\in\descendantset_{\vertex}\), the walk with transition matrix \(\parentN\) starting at \(\othervertex\) reaches \(\vertex\) at step \(\sourceindex=\treeDist(\othervertex,\vertex)\). It visits \(\vertex\) only at that step if \(\vertex\ne\rootvertex\), and stays at \(\vertex\) from step \(\sourceindex\) onward if \(\vertex=\rootvertex\). Since a walk started at a vertex \(\othervertex\) outside \(\descendantset_{\vertex}\) cannot reach \(\vertex\), we have
\begin{equation}\label{eq:walk}
 \walkend(\othervertex,\vertex)=
 \begin{cases}
  \haltfactor(\vertex)\damping^{\treeDist(\othervertex,\vertex)},&
      \othervertex\in\descendantset_{\vertex},\\
  0,&\text{otherwise}.
 \end{cases}
\end{equation}

With this notation, we are now ready to define the PageRank based attribute network model. Set  \(\rankscore(\vertex)=\pageat{\vertex}\) in the definition of \eqref{eq:target}. For an incoming vertex \(n+1\) with attribute \(\vertextype_{n+1} = s\), write \(\ranklaw=\lawfor{\rankscore}\) and \(\rankZ=\normalizerfor{\rankscore}\). The attachment probability of \(\vertex\) is then given by
\begin{equation}\label{eq:prtarget}
 \begin{aligned}
 \ranklaw(\vertex\mid\filtration_{\nedges})
 &=\frac{\weightS(\vertex)\pageat{\vertex}}{\rankZ},\\
 \rankZ&=\sum_{\othervertex\in\vertices}\weightS(\othervertex)\pageat{\othervertex}.
 \end{aligned}
\end{equation}

\subsection{Local redirection for PageRank}\label{sec:geometric}


For any vertex \(\othervertex \in \vertexset_n\) and an ancestor \(\vertex\) of \(\othervertex\),
including \(\othervertex\) itself, define
\begin{equation}\label{eq:A}
 \ranktest(\othervertex,\vertex)
 =\frac{\weightS(\vertex)}{\ratioS\weightS(\othervertex)}
 =\frac{\minS}{\weightS(\othervertex)}
  \frac{\weightS(\vertex)}{\maxS}.
\end{equation}
Both factors in the product lie in \((0,1]\), and
\(\muS(\othervertex)\ranktest(\othervertex,\vertex)=\weightS(\vertex)/(\ratioS\totalS)\)
does not depend on \(\othervertex\). Recall that \(\haltfactor(\vertex)=1-\damping\) for all non-root vertices, and \(\haltfactor(\rootvertex)=1\). Our local redirection algorithm for PageRank is:

\begin{redirectionrule}\label{alg:rank}
\begin{trialsteps}
 \item Draw \(\startvertex\sim\muS\), retain its attribute, and set \(\vertex=\startvertex\).
 \item Choose exactly one of the following actions:
 \begin{enumerate}[decisions]
 \item \action{Accept} \(\vertex\) with probability \(\haltfactor(\vertex)\ranktest(\startvertex,\vertex)\).
 \item \action{Redirect} with probability \(1-\haltfactor(\vertex)\). Set \(\vertex=\parentmap(\vertex)\) and repeat step~2.
 \item \action{Restart} with probability \(\haltfactor(\vertex)[1-\ranktest(\startvertex,\vertex)]\). Return to
   step~1.
 \end{enumerate}
\end{trialsteps}
\end{redirectionrule}

The probabilities of acceptance and restart sum to \(\haltfactor(\vertex)\), so all three probabilities sum to one. At the root, the algorithm either accepts the root or restarts.

With \(\incomingtype\), \(\damping\), and the kernel fixed, the algorithm needs only the attributes of the starting and current vertices, the ability to recognize the root, and the parent map after each draw. It  does not need to compute the PageRank scores.


\begin{theorem}\label{thm:prexact}
Fix \(\nedges\ge1\), an admissible tree \(\tree_{\nedges}\), an incoming attribute \(\incomingtype\), and \(0<\damping<1\). Under \(\condprob\), the vertex accepted by Algorithm~\ref{alg:rank} has law \(\ranklaw(\cdot\mid\filtration_{\nedges})\). Applying this algorithm at each arrival reproduces the law of the growing tree with attachment probabilities~\eqref{eq:prtarget}.

\resultcontinuation Further, the number of trials until acceptance, \(\trialcount\), is a geometric random variable with success probability
\begin{equation}\label{eq:alpha}
 \rankalpha=\frac{\nvertices\rankZ}{\ratioS\totalS}.
\end{equation}
\end{theorem}
\begin{proof}
In one trial, let \(\startvertex\) be the starting vertex and \(\targetvertex\) the vertex at
which the trial ends, either by acceptance or restart. Set \(\trialoutcome=\targetvertex\) on acceptance and
\(\trialoutcome=\trialreject\) on restart. Since each move reduces the distance to the root by
one and a move at the root has probability zero, the trial ends after at most
\(\treeDist(\startvertex,\rootvertex)\) moves.

Throughout the following calculation take \(\othervertex\in\descendantset_{\vertex}\)
and put \(\sourceindex=\treeDist(\othervertex,\vertex)\).
Given \(\startvertex=\othervertex\), reaching \(\vertex\) requires
\(\sourceindex\) moves, each with conditional probability \(\damping\). Upon reaching \(\vertex\), the trial ends with probability \(\haltfactor(\vertex)\). Hence, by \eqref{eq:walk},
\[
 \condprob(\startvertex=\othervertex,\targetvertex=\vertex)
 =\muS(\othervertex)\damping^{\sourceindex}\haltfactor(\vertex)
 =\muS(\othervertex)\walkend(\othervertex,\vertex)>0.
\]
Given that a trial starting from \(\othervertex\) reaches \(\vertex\), the probability of
acceptance at this visit is \(\haltfactor(\vertex)\ranktest(\othervertex,\vertex)\).
Consequently,
\begin{align*}
 \condprob(\trialoutcome=\vertex\mid\startvertex=\othervertex,\targetvertex=\vertex)
 &=\frac{\condprob(\startvertex=\othervertex,\targetvertex=\vertex,\trialoutcome=\vertex)}
         {\condprob(\startvertex=\othervertex,\targetvertex=\vertex)}\\
 &=\frac{\muS(\othervertex)\damping^{\sourceindex}\haltfactor(\vertex)
                  \ranktest(\othervertex,\vertex)}
         {\muS(\othervertex)\damping^{\sourceindex}\haltfactor(\vertex)}
 =\ranktest(\othervertex,\vertex).
\end{align*}
Since \(\trialoutcome=\vertex\) implies \(\targetvertex=\vertex\), we obtain
from \eqref{eq:start} and \eqref{eq:A}
\begin{align*}
 \condprob(\startvertex=\othervertex,\trialoutcome=\vertex)
 &=\muS(\othervertex)\walkend(\othervertex,\vertex)\ranktest(\othervertex,\vertex)\\
 &=\frac{\weightS(\othervertex)}{\totalS}\walkend(\othervertex,\vertex)
   \frac{\weightS(\vertex)}{\ratioS\weightS(\othervertex)}\\
 &=\frac{\weightS(\vertex)}{\ratioS\totalS}\walkend(\othervertex,\vertex).
\end{align*}
Summing over \(\othervertex\in\descendantset_{\vertex}\) and using \eqref{eq:score}, \eqref{eq:prtarget}
and \eqref{eq:alpha}, we obtain
\begin{equation}\label{eq:one}
 \begin{aligned}
 \condprob(\trialoutcome=\vertex)
 &=\frac{\weightS(\vertex)}{\ratioS\totalS}
   \sum_{\othervertex\in\descendantset_{\vertex}}\walkend(\othervertex,\vertex)\\
 &=\frac{\nvertices\weightS(\vertex)\pageat{\vertex}}{\ratioS\totalS}
 =\rankalpha\ranklaw(\vertex).
 \end{aligned}
\end{equation}
Since a successful trial accepts exactly one vertex, summing \eqref{eq:one} over all vertices \(\vertex\) gives
\[
 \condprob(\trialoutcome\ne\trialreject)
 =\frac{\nvertices}{\ratioS\totalS}
  \sum_{\vertex\in\vertices}\weightS(\vertex)\pageat{\vertex}
 =\frac{\nvertices\rankZ}{\ratioS\totalS}=\rankalpha>0.
\]
Consequently,
\[
 \condprob(\trialoutcome=\vertex\mid\trialoutcome\ne\trialreject)
 =\frac{\condprob(\trialoutcome=\vertex)}{\rankalpha}
 =\ranklaw(\vertex).
\]

Under \(\condprob\), successive potential trials are independent and identically distributed.
For their outcomes \(\trialoutcome_1,\trialoutcome_2,\ldots\), let
\[
 \trialcount=\inf\{\trialindex\ge1:\trialoutcome_{\trialindex}\ne\trialreject\},
 \qquad\inf\varnothing=\infty.
\]
Vertex \(\vertex\) is accepted during trial \(\trialindex\) exactly when the first \(\trialindex-1\) trials end in restarts, and trial \(\trialindex\) accepts \(\vertex\). Hence, for \(\trialindex\ge1\),
\[
 \condprob(\trialcount=\trialindex,\trialoutcome_{\trialindex}=\vertex)
 =(1-\rankalpha)^{\trialindex-1}\rankalpha\ranklaw(\vertex).
\]
Summing over \(\vertex\) gives
\[
 \condprob(\trialcount=\trialindex)=(1-\rankalpha)^{\trialindex-1}\rankalpha.
\]
Hence \(\trialcount\) is geometric with success probability \(\rankalpha\). For
\(\trialindex\ge0\), \(\condprob(\trialcount>\trialindex)=(1-\rankalpha)^{\trialindex}\to0\),
so the algorithm terminates almost surely. Summing over \(\trialindex\) gives
\[
 \condprob(\trialoutcome_{\trialcount}=\vertex)
 =\ranklaw(\vertex)\sum_{\trialindex\ge1}(1-\rankalpha)^{\trialindex-1}\rankalpha
 =\ranklaw(\vertex).
\]
The incoming attribute has law \(\typelaw\) independently of the history, so
conditioning only on \(\filtration_{\nedges}\) gives
\[
 \prob(\vertextype_{\nedges+1}=\incomingtype,\,
        \parentmap(\nedges+1)=\vertex\mid\filtration_{\nedges})
 =\typelaw_{\incomingtype}\ranklaw(\vertex\mid\filtration_{\nedges}).
\]
Since this equality holds at each \(n \ge 1\), we conclude that using Algorithm~\ref{alg:rank} at each arrival reproduces the law for the growing tree with attachment probabilities~\eqref{eq:prtarget}. 
\end{proof}

Next, we obtain bounds on the expected number of trials and parent moves made by Algorithm~\ref{alg:rank}. Define
\begin{equation}\label{eq:mean}
 \rankmoves=\sum_{\othervertex\in\vertices}\muS(\othervertex)
 \sum_{\sourceindex=1}^{\depth(\othervertex)}\damping^{\sourceindex},\qquad
 \ranklower=1-\damping+\frac{\damping}{\ratioS},
\end{equation}
where inner sum in the first term is set to zero at the root. \(\rankmoves\) is the expected number of parent moves in one trial, while \(\ranklower/\ratioS\) is a lower bound on the probability of acceptance in one trial. Since \(\ratioS\ge1\), we have \(1/\ratioS\le\ranklower\le1\).

\begin{corollary}\label{cor:cost}
For \ruleC\ on any admissible tree with \(\nedges\ge1\) and \(0<\damping<1\), the expected number of
trials and the expected number of parent moves satisfy
\begin{align}
 \condmean\trialcount&=\frac{\ratioS\totalS}{\nvertices\rankZ}
 \le\frac{\ratioS}{\ranklower},\label{eq:prcost}\\
 \condmean\movecount&=\rankmoves\condmean\trialcount
 \le\frac{\damping\ratioS}{(1-\damping)\ranklower}.\label{eq:prmoves}
\end{align}
\end{corollary}
\begin{proof}
By Theorem~\ref{thm:prexact}, \(\trialcount\) is a geometric random variable with success
probability \(\rankalpha\). Using \eqref{eq:alpha}, we obtain
\[
 \condmean\trialcount
 =\frac{1}{\rankalpha}
 =\frac{\ratioS\totalS}{\nvertices\rankZ}.
\]
As in the proof of Theorem~\ref{thm:prexact}, let \(\startvertex\) be the starting vertex,
\(\targetvertex\) the endpoint, and \(\trialoutcome\) the outcome of one trial.
For \(\othervertex\in\descendantset_{\vertex}\), \eqref{eq:A} gives
\[
 \ranktest(\othervertex,\othervertex)=\frac{1}{\ratioS},
 \qquad
 \ranktest(\othervertex,\vertex)\ge
 \frac{\minS}{\ratioS\maxS}=\frac{1}{\ratioS^2}.
\]
For \(\othervertex\ne\rootvertex\), a trial starting at \(\othervertex\) stops at \(\othervertex\) with probability \(1-\damping\), and at a strict ancestor of \(\othervertex\) with probability \(\damping\).
Conditioning on \(\targetvertex\) then gives
\begin{align*}
 \condprob(\trialoutcome\ne\trialreject\mid\startvertex=\othervertex)
 &=\frac{1-\damping}{\ratioS}
   +\sum_{\substack{\vertex:\,\othervertex\in\descendantset_{\vertex}\\\vertex\ne\othervertex}}\walkend(\othervertex,\vertex)
     \ranktest(\othervertex,\vertex)\\
 &\ge\frac{1-\damping}{\ratioS}+\frac{\damping}{\ratioS^2}
 =\frac{\ranklower}{\ratioS}.
\end{align*}
If \(\startvertex=\rootvertex\), then \(\targetvertex = \rootvertex\) and the trial ends immediately, succeeding with probability \(1/\ratioS\ge\ranklower/\ratioS\). The lower bound is independent of \(\othervertex\), so averaging over \(\startvertex\sim\muS\) gives \(\rankalpha\ge\ranklower/\ratioS\). Since \(\condmean\trialcount = 1/\rankalpha\), \eqref{eq:prcost} follows immediately.

For each potential trial \(\trialindex\), let \(\startvertex_{\trialindex}\) be its starting vertex and
\(\trialmoves_{\trialindex}\) its number of parent moves. To make at least \(\sourceindex\)
moves, the first \(\sourceindex\) decisions must all be to redirect to the parent. Each has conditional probability \(\damping\) until the root is reached. Thus for integers \(\sourceindex\ge1\),
\[
 \condprob(\trialmoves_{\trialindex}\ge\sourceindex\mid\startvertex_{\trialindex}=\othervertex)=
 \begin{cases}
 \damping^{\sourceindex},&\sourceindex\le\depth(\othervertex),\\
 0,&\sourceindex>\depth(\othervertex).
 \end{cases}
\]
Since \(\trialmoves_{\trialindex}=\sum_{\sourceindex\ge1}
\indicator_{\{\trialmoves_{\trialindex}\ge\sourceindex\}}\), summing these probabilities
and averaging over \(\startvertex_{\trialindex}\sim\muS\) gives, by \eqref{eq:mean},
\[
 \condmean\trialmoves_{\trialindex}=\rankmoves
 \le\sum_{\sourceindex\ge1}\damping^{\sourceindex}
 =\frac{\damping}{1-\damping}.
\]
The total number of moves and trials can be written as
\[
 \movecount=\sum_{\trialindex\ge1}\indicator_{\{\trialcount\ge\trialindex\}}\trialmoves_{\trialindex},
 \qquad
 \trialcount=\sum_{\trialindex\ge1}\indicator_{\{\trialcount\ge\trialindex\}}.
\]
The event \(\{\trialcount\ge\trialindex\}\) depends only on the first
\(\trialindex-1\) trials and is therefore independent of \(\trialmoves_{\trialindex}\)
under \(\condprob\). Since all summands are nonnegative, interchanging the sum and expectation, and using this independence, gives
\begin{align*}
 \condmean\movecount
 &=\sum_{\trialindex\ge1}\condmean[
    \indicator_{\{\trialcount\ge\trialindex\}}\trialmoves_{\trialindex}]\\
 &=\rankmoves\sum_{\trialindex\ge1}\condprob(\trialcount\ge\trialindex)
 =\rankmoves\condmean\trialcount .
\end{align*}
Using \(\rankmoves\le\damping/(1-\damping)\) and \eqref{eq:prcost} now gives
\eqref{eq:prmoves}.
\end{proof}

\section{Restarts in redirection algorithms}\label{sec:transport}

In the homogeneous setting, both affine preferential attachment \cite{krapivsky2001organization,krapivsky2024magic} and PageRank attachment~\cite{chebolu2008pagerank,banerjee2024coevolving} can be realized by local single-start algorithms. In this section, we investigate when restarts are necessary to realize a prescribed target law \(\routingtarget\) from an initial law \(\initiallaw\).

We first establish a necessary and sufficient condition for the existence of a single-start algorithm and determine the minimum expected number of restarts among all redirection algorithms realizing \(\routingtarget\) from \(\initiallaw\). We then apply these results to degree-based and PageRank attachment trees.

Throughout this section, we relax the restriction on using only local information for decisions. Each redirection must still be from a non-root vertex to its parent, but decisions may depend on the entire tree and the full history of trials and decisions.

\subsection{Theoretical constraints}

Fix a finite rooted tree and positive initial and target laws \(\initiallaw\) and
\(\routingtarget\) on its vertices. For any vertex \(\vertex\), recall that
\(\descendantset_{\vertex}\) consists of \(\vertex\) and all its descendants, and write
\[
 \initiallaw(\descendantset_{\vertex})=\sum_{\othervertex\in\descendantset_{\vertex}}\initiallaw(\othervertex),\qquad
 \routingtarget(\descendantset_{\vertex})=\sum_{\othervertex\in\descendantset_{\vertex}}\routingtarget(\othervertex).
\]
Let \(\scoreset=\descendantset_{\vertex}\) be a proper descendant subtree. The only edge joining \(\scoreset\) to its complement connects \(\vertex\) to \(\parentmap(\vertex)\). Within a single trial, a parent move may leave \(\scoreset\) but never enter it. Thus an algorithm with one draw cannot realize \(\routingtarget\) if
\(\routingtarget(\scoreset)>\initiallaw(\scoreset)\) for some such \(\scoreset\). We show that the largest ratio \(\routingtarget(\scoreset)/\initiallaw(\scoreset)\) over all descendant subtrees, including the whole tree, is the minimum expected number of draws.

For each trial we condition on the history just before its initial draw. The draw \(\startvertex\sim\initiallaw\) is independent of this history, but the decisions within the trial need not be. At each vertex the algorithm may accept it, move to its parent, or restart. Let \(\trialoutcome\) denote the outcome of the trial, and set \(\trialoutcome = \vertex\) if the trial accepts \(\vertex\), and \(\trialoutcome=\trialreject\) if it requests a restart. If \(\successprob=\prob(\trialoutcome\ne\trialreject)>0\), the conditional law of \(\trialoutcome\) given acceptance is \(\routingtarget\) exactly when \(\prob(\trialoutcome=\vertex)=\successprob\routingtarget(\vertex)\) for every \(\vertex\).

The following theorem specializes the tree criterion of \cite{gabrielli2019stochastic} to redirection algorithms in which each trial succeeds with probability \(\successprob\) and, conditional on success, returns a vertex with law \(\routingtarget\).

\begin{theorem}\label{thm:transport}
Fix \(0<\successprob\le1\). There exists a redirection algorithm in which each trial
begins with a draw from \(\initiallaw\), succeeds with probability \(\successprob\), and,
conditional on success, returns a vertex with law \(\routingtarget\) if and only if
\begin{equation}\label{eq:subtreecriterion}
 \successprob\routingtarget(\descendantset_{\vertex})
 \le\initiallaw(\descendantset_{\vertex})
 \quad\hbox{for every }\vertex.
\end{equation}
When these inequalities hold, the algorithm can be chosen to request restarts only at the
root. In particular, a single-start algorithm realizing \(\routingtarget\) exists if and
only if \eqref{eq:subtreecriterion} holds with \(\successprob=1\).
\end{theorem}
\begin{proof}
For necessity, consider the first trial of such an algorithm, and let \(\startvertex \sim \initiallaw\) be the starting vertex. On acceptance, \(\trialoutcome\) lies on the path from \(\startvertex\) to the root. For any vertex \(\vertex\), if \(\trialoutcome\in\descendantset_{\vertex}\), then \(\vertex\) lies on the path from \(\trialoutcome\) to the root and therefore also on the path from \(\startvertex\) to the
root. Thus \(\{\trialoutcome\in\descendantset_{\vertex}\}\subseteq\{\startvertex\in\descendantset_{\vertex}\}\). Summing the acceptance probabilities over the subtree then gives
\[
 \successprob\routingtarget(\descendantset_{\vertex})
 =\prob(\trialoutcome\in\descendantset_{\vertex})
 \le\prob(\startvertex\in\descendantset_{\vertex})
 =\initiallaw(\descendantset_{\vertex}).
\]
This proves necessity of the condition for all algorithms that only allow moves to parents.

Conversely, suppose \eqref{eq:subtreecriterion} holds. We construct a redirection algorithm that achieves target distribution \(\routingtarget\) and restarts only at the root. Start by defining
\[
 \arrivalmass_{\vertex}:=\initiallaw(\descendantset_{\vertex})
 -\successprob\routingtarget(\descendantset_{\vertex}\setminus\{\vertex\}).
\]
Then \(\arrivalmass_{\vertex}\ge\successprob\routingtarget(\vertex)>0\). Suppose a trial starts at some descendant \(\othervertex\) of \(\vertex\), and reaches \(\vertex\) after a sequence of parent moves. Upon reaching \(\vertex\), accept it with probability \(\successprob\routingtarget(\vertex)/\arrivalmass_{\vertex}\). Otherwise move to its parent \(\parentmap(\vertex)\) if \(\vertex \ne \rootvertex\), or restart if \(\vertex=\rootvertex\).

Let \(\visitevent_{\vertex}\) be the event that the trial visits \(\vertex\). Reaching \(\vertex\) requires
\(\startvertex\in\descendantset_{\vertex}\). Conversely, a trial beginning in \(\descendantset_{\vertex}\) reaches \(\vertex\) unless it first accepts a strict descendant. Thus we have the disjoint union
\[
 \{\startvertex\in\descendantset_{\vertex}\}
 =\visitevent_{\vertex}\sqcup
 \{\trialoutcome\in\descendantset_{\vertex}\setminus\{\vertex\}\}.
\]

We prove \(\prob(\trialoutcome=\vertex)=\successprob\routingtarget(\vertex)\) by induction on \(|\descendantset_{\vertex}|\). Assume the claim for all strict descendants of \(\vertex\). By the disjoint union,
\begin{align*}
 \prob(\visitevent_{\vertex})
 &=\initiallaw(\descendantset_{\vertex})
 -\sum_{\othervertex\in\descendantset_{\vertex}\setminus\{\vertex\}}
    \prob(\trialoutcome=\othervertex)\\
 &=\initiallaw(\descendantset_{\vertex})
 -\successprob\routingtarget(\descendantset_{\vertex}\setminus\{\vertex\})
 =\arrivalmass_{\vertex}.
\end{align*}
For a leaf the sum is empty, so
\(\prob(\visitevent_{\vertex})=\initiallaw(\vertex)=\arrivalmass_{\vertex}\). Since
\(\{\trialoutcome=\vertex\}\subseteq\visitevent_{\vertex}\) and \(\arrivalmass_{\vertex}>0\), we get
\[
 \prob(\trialoutcome=\vertex)
 =\prob(\visitevent_{\vertex})\prob(\trialoutcome=\vertex\mid\visitevent_{\vertex})
 =\arrivalmass_{\vertex}\frac{\successprob\routingtarget(\vertex)}{\arrivalmass_{\vertex}}
 =\successprob\routingtarget(\vertex).
\]
Each trial makes at most \(\depth(\startvertex)\) parent moves. Summing over \(\vertex\) gives success probability \(\successprob\), and conditional on success, the accepted vertex has law \(\routingtarget\). After each restart, repeat this process starting with an independent draw from \(\initiallaw\). The probability of no acceptance in the first \(\sourceindex\) trials is \((1-\successprob)^{\sourceindex}\), which tends to zero. Since the conditional law on success is \(\routingtarget\) in every trial, the first accepted vertex has law \(\routingtarget\). If \(\successprob=1\), the first trial succeeds almost surely.
\end{proof}

We get the following corollary as an immediate consequence of Theorem~\ref{thm:transport}.
\begin{corollary}\label{cor:optimal}
For positive laws \(\initiallaw,\routingtarget\) on the tree, set
\[
 \optimalsuccess:=\min_{\vertex}\frac{\initiallaw(\descendantset_{\vertex})}
                                      {\routingtarget(\descendantset_{\vertex})},
 \qquad
 \optimalcost:=\max_{\vertex}\frac{\routingtarget(\descendantset_{\vertex})}
                                   {\initiallaw(\descendantset_{\vertex})}.
\]
Then \(0<\optimalsuccess\le1\), \(\optimalcost=\optimalsuccess^{-1}\), and:
\begin{enumerate}[partslist]
\item For any trial beginning with a draw from \(\initiallaw\)
  in which the accepted vertex has law \(\routingtarget\)
  conditional on success, the probability of success is at most
  \(\optimalsuccess\).

\item For any redirection algorithm with initial law \(\initiallaw\)
  and final output law \(\routingtarget\), the expected number of
  draws until acceptance is at least \(\optimalcost\), and the
  expected number of restarts is at least \(\optimalcost-1\).
\end{enumerate}
Both bounds are attained by the redirection algorithm constructed in the proof of Theorem~\ref{thm:transport} with \(\successprob=\optimalsuccess\).
\end{corollary}
\begin{proof}
For any finite tree, the ratios defined in the statement are positive at every descendant subtree and equals 1 at \(\vertex=o\). Since there are only finitely many descendant subtrees, \(0<\optimalsuccess\le1\) and \(\optimalcost=1/\optimalsuccess \ge 1\). Moreover, \(\optimalsuccess\) satisfies \eqref{eq:subtreecriterion} by definition. Thus the algorithm constructed in the proof of Theorem~\ref{thm:transport} with \(\successprob=\optimalsuccess\) has success probability \(\optimalsuccess\) in each trial and conditional output law \(\routingtarget\) on success. Since the trials are independent, the final output has law \(\routingtarget\) and \(\trialcount\) is a geometric random variable with mean \(1/\optimalsuccess=\optimalcost\). Hence both bounds are attained.

\emph{(i)} The necessity argument of Theorem~\ref{thm:transport} shows that for every vertex \(\vertex\),
\[
 \successprob\routingtarget(\descendantset_{\vertex})
 =\prob(\trialoutcome\in\descendantset_{\vertex})
 \le\prob(\startvertex\in\descendantset_{\vertex})
 =\initiallaw(\descendantset_{\vertex}).
\]
Dividing by \(\routingtarget(\descendantset_{\vertex})>0\) and minimizing over \(\vertex\) gives \(\successprob\le\optimalsuccess\).

\emph{(ii)} Consider any redirection algorithm with initial law \(\initiallaw\) and final output law \(\routingtarget\). Let \(\startvertex_1,\startvertex_2,\ldots\) be independent
draws from \(\initiallaw\), and let \(\trialoutcome_{\trialindex}\) be the outcome of trial
\(\trialindex\) when it occurs. Let \(\trialcount\) be index of the first successful trial. The algorithm returns \(\finalvertex\).

For any descendant subtree \(\scoreset=\descendantset_{\vertex}\), parent moves cannot enter \(\scoreset\) from outside. Thus \(\finalvertex\in\scoreset\) implies \(\startvertex_{\trialcount}\in\scoreset\), so
\[
 \indicator_{\{\finalvertex\in\scoreset\}}
 \le\sum_{\trialindex\ge1}
 \indicator_{\{\trialcount\ge\trialindex\}}
 \indicator_{\{\startvertex_{\trialindex}\in\scoreset\}}.
\]
The event \(\{\trialcount\ge\trialindex\}\) is determined before draw \(\trialindex\). Since \(\startvertex_{\trialindex}\) is independent of the preceding history, it is independent of this event. Since the summands are all nonnegative, interchanging the order of sum and expectation and using this independence gives
\begin{align*}
 \routingtarget(\scoreset)
 &\le\sum_{\trialindex\ge1}
 \prob(\trialcount\ge\trialindex,\,
       \startvertex_{\trialindex}\in\scoreset)\\
 &=\initiallaw(\scoreset)
 \sum_{\trialindex\ge1}\prob(\trialcount\ge\trialindex)
 =\initiallaw(\scoreset)\expectation[\trialcount].
\end{align*}
Dividing by \(\initiallaw(\scoreset)>0\) and maximizing over \(\vertex\) gives
\[
 \expectation[\trialcount]\ge\optimalcost,
 \qquad
 \expectation[\trialcount-1]\ge\optimalcost-1.
\]
\end{proof}

\begin{remark}
For a fixed tree, \(\initiallaw,\routingtarget\) and \(\successprob\), the decision probabilities in the construction of Theorem~\ref{thm:transport} depend only on the current vertex, regardless of the starting vertex or the path taken. We call such an algorithm \emph{memoryless}. Attaining the minimum in Corollary~\ref{cor:optimal} may require information about entire descendant subtrees. Algorithms~\ref{alg:power}--\ref{alg:rank} use only local information after each draw but may remember earlier decisions or the attribute of the starting vertex.
\end{remark}

\subsection{Necessity of restarts}\label{sec:obstructions}

For the attachment laws in \eqref{eq:target}, Theorem~\ref{thm:transport} with \(\successprob=1\) rules out a single-start algorithm from \(\muS\) exactly when \(\scorelaw(\scoreset)>\muS(\scoreset)\) for some proper descendant subtree \(\scoreset\). For any nonempty \(\vertexsubset\subseteq\vertices\), define its \emph{affinity-weighted mean attractiveness} by
\[
 \scoremean(\vertexsubset):=
 \frac{\sum_{\vertex\in\vertexsubset}\weightS(\vertex)\structscore(\vertex)}
      {\sum_{\vertex\in\vertexsubset}\weightS(\vertex)}.
\]
The following lemma reformulates \eqref{eq:subtreecriterion} by comparing the affinity-weighted mean attractiveness of each proper descendant subtree with that of its complement. To rule out a single-start algorithm, it suffices to find a proper descendant subtree \(S\) such that \(\overline{f}_s(S)>\overline{f}_s(S^c)\).

\begin{lemma}\label{lem:mean-obstruction}
Fix an admissible tree, an incoming attribute \(\incomingtype\), and a positive score
\(\structscore\). For every nonempty \(\vertexsubset\subseteq\vertices\),
\begin{equation}\label{eq:averagecriterion}
 \frac{\scorelaw(\vertexsubset)}{\muS(\vertexsubset)}
 =\frac{\scoremean(\vertexsubset)}{\scoremean(\vertices)}.
\end{equation}
No single-start algorithm from \(\muS\) realizes \(\scorelaw\) if and only if there
exists a proper descendant subtree \(\scoreset\) such that
\[
 \scoremean(\scoreset)>\scoremean(\scoreset^c),
 \qquad \scoreset^c=\vertices\setminus\scoreset.
\]
\end{lemma}
\begin{proof}
Recall from \eqref{eq:target} and \eqref{eq:start} that
\[
 \scorelaw(\vertex)=\frac{\weightS(\vertex)\structscore(\vertex)}{\scoreZ},
 \qquad
 \muS(\vertex)=\frac{\weightS(\vertex)}{\totalS}.
\]
For any nonempty \(\vertexsubset\subseteq\vertices\),
\begin{align*}
 \sum_{\vertex\in\vertexsubset}\muS(\vertex)\structscore(\vertex)
 &=\frac{\sum_{\vertex\in\vertexsubset}\weightS(\vertex)}{\totalS}
    \,\scoremean(\vertexsubset)\\
 &=\muS(\vertexsubset)\scoremean(\vertexsubset).
\end{align*}
Taking \(\vertexsubset=\vertices\) gives \(\scoremean(\vertices)=\scoreZ/\totalS\). Hence
\begin{align*}
 \scorelaw(\vertexsubset)
 &=\frac{\totalS}{\scoreZ}
 \sum_{\vertex\in\vertexsubset}\muS(\vertex)\structscore(\vertex)\\
 &=\muS(\vertexsubset)\frac{\scoremean(\vertexsubset)}{\scoremean(\vertices)},
\end{align*}
which proves \eqref{eq:averagecriterion} since \(\muS(\vertexsubset)>0\).

For a proper descendant subtree \(\scoreset\), split the sum over
\(\vertices=\scoreset\sqcup\scoreset^c\):
\begin{align*}
 \scoremean(\vertices)
 &=\sum_{\vertex\in\scoreset}\muS(\vertex)\structscore(\vertex)
 +\sum_{\vertex\in\scoreset^c}\muS(\vertex)\structscore(\vertex)\\
 &=\muS(\scoreset)\scoremean(\scoreset)+\muS(\scoreset^c)\scoremean(\scoreset^c).
\end{align*}
Since \(1-\muS(\scoreset)=\muS(\scoreset^c)\), subtraction gives
\[
 \scoremean(\scoreset)-\scoremean(\vertices)
 =\muS(\scoreset^c)\bigl[\scoremean(\scoreset)-\scoremean(\scoreset^c)\bigr].
\]
By \eqref{eq:averagecriterion} and the positivity of \(\muS(\scoreset)\),
\(\muS(\scoreset^c)\), and \(\scoremean(\vertices)\),
\begin{align*}
 \scorelaw(\scoreset)>\muS(\scoreset)
 &\iff \scoremean(\scoreset)>\scoremean(\vertices)\\
 &\iff \scoremean(\scoreset)>\scoremean(\scoreset^c).
\end{align*}
By Theorem~\ref{thm:transport} with \(\successprob=1\), a single-start algorithm exists if and only if
\[
 \scorelaw(\descendantset_{\vertex})
 \le\muS(\descendantset_{\vertex})
 \qquad\text{for every }\vertex\in\vertices.
\]
Equality always holds at \(\vertex = o\) with \(\successprob = 1\). Thus no single-start algorithm exists if and only if there exists some proper descendant subtree \(\scoreset\) such that \(\scoremean(\scoreset)>\scoremean(\scoreset^c)\).
\end{proof}

By \eqref{eq:averagecriterion} and Corollary~\ref{cor:optimal}, the minimum expected
number of draws required to realize \(\scorelaw\) is
\[
 \optimalcost=\frac{\max_{\vertex}\scoremean(\descendantset_{\vertex})}{\scoremean(\vertices)}.
\]

\begin{proposition}\label{prop:powerone}
Fix the incoming attribute \(\incomingtype\).
\begin{enumerate}[caseslist]
\item For \(\degreepower=1\), a single-start algorithm from \(\muS\) realizes
  \(\attachment_{\incomingtype,1}\) on every admissible tree if and only if \(\ratioS=1\).
\item For each \(0<\degreepower<1\) and every positive kernel, there exist trees on which no
  single-start algorithm from \(\muS\) realizes \(\powerlaw\), regardless of the
  attribute assignment.
\end{enumerate}
\end{proposition}
\begin{proof}
If \(\degreepower=1\) and \(\ratioS=1\), Algorithm~\ref{alg:power} accepts either the
starting vertex or its parent without a restart.

To prove the necessity of \(\ratioS=1\) in part~(i) and establish part~(ii), we construct the following family of trees. For each integer \(\pathsize\ge2\), join \(\rootvertex\) to \(\hubone\) by the path \(\rootvertex,\vertex_1,\ldots,\vertex_{\pathsize},\hubone\). Attach leaves \(\leftleaf_1,\ldots,\leftleaf_{\pathsize}\) to \(\rootvertex\) and leaves \(\rightleaf_1,\ldots,\rightleaf_{\pathsize}\) to \(\hubone\). Assign vertex labels so that each parent is older than its children. Figure~\ref{fig:degree-tree} illustrates the resulting tree.

The subtree \(\scoreset=\descendantset_{\vertex_1}\) consists of the \(\pathsize\)
intermediate vertices of degree two, \(\hubone\) of degree \(\pathsize+1\), and
its \(\pathsize\) leaves. Its complement consists of \(\rootvertex\) and its
\(\pathsize\) leaves. Counting the loop twice gives \(\degree_{\rootvertex}=\pathsize+3\).

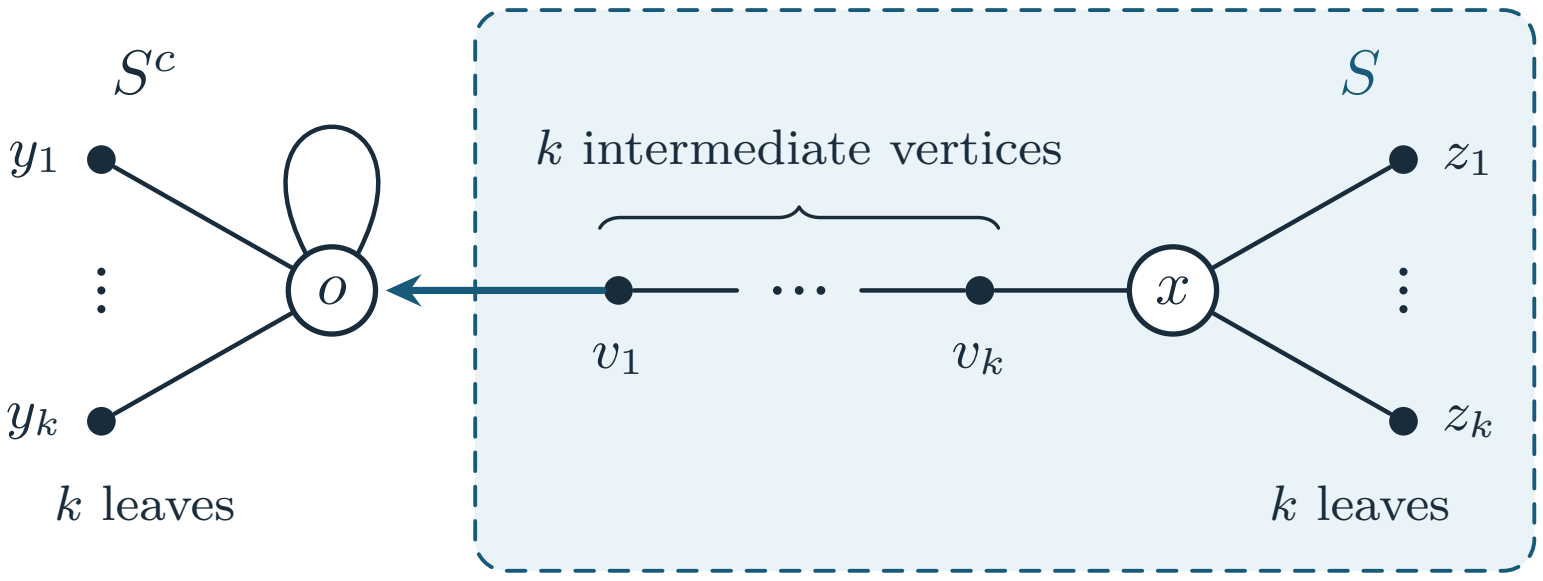
\begin{figure}[!htbp]
\centering
\degreepicture{%
\begin{tikzpicture}[degree diagram]
  \path[degree boundary]
        (76,-45) rectangle (246,45);
  \node[region] at (23,35) {$\scoreset^{c}$};
  \node[region,text=treeBlue] at (218,35) {$\scoreset$};

  \node[hub] (root) at (53,0) {$\rootvertex$};
  \node[hub] (tip) at (188,0) {$\hubone$};
  \draw[link] (root.125) .. controls (35,33) and (71,33) .. (root.55);

  \foreach \side/\parent/\pos/\labelpos in {a/root/16/23,b/tip/225/218}{
    \node[dot] (\side top) at (\pos,21) {};
    \node[dot] (\side bot) at (\pos,-21) {};
    \draw[link] (\side top) -- (\parent);
    \draw[link] (\side bot) -- (\parent);
    \foreach \yy in {-3,0,3} \fill[treeInk] (\pos,\yy) circle (.65pt);
    \node[labeltext] at (\labelpos,-34) {$\pathsize$ leaves};
  }
  \node[inner sep=0pt,anchor=east] at (10,21) {$\leftleaf_1$};
  \node[inner sep=0pt,anchor=east] at (10,-21) {$\leftleaf_{\pathsize}$};
  \node[inner sep=0pt,anchor=west] at (231,21) {$\rightleaf_1$};
  \node[inner sep=0pt,anchor=west] at (231,-21) {$\rightleaf_{\pathsize}$};

  \node[dot] (first) at (99,0) {};
  \node[dot] (last) at (157,0) {};
  \draw[link] (first) -- (118,0) (138,0) -- (last) (last) -- (tip);
  \foreach \xx in {124.5,128,131.5} \fill[treeInk] (\xx,0) circle (.7pt);
  \node[inner sep=0pt] at (99,-11) {$\vertex_1$};
  \node[inner sep=0pt] at (157,-11) {$\vertex_{\pathsize}$};
  \draw[decorate,decoration={brace,amplitude=3.4pt},line width=.55pt]
        (96,10) -- (160,10);
  \node[labeltext] at (128,23) {$\pathsize$ intermediate vertices};

  \draw[degree arrow]
        (first) -- (root);
\end{tikzpicture}%
}
\caption{Illustration of the tree for \(\pathsize\ge2\). The shaded subtree
  \(\scoreset=\descendantset_{\vertex_1}\) contains \(2\pathsize+1\) vertices.}
\label{fig:degree-tree}
\end{figure}

\emph{(i)} Suppose \(\ratioS>1\) and set \(\structscore(\vertex)=\degree_{\vertex}\). It suffices to find one attribute assignment for which the affinity-weighted mean degree inside \(\scoreset\) exceeds that of its complement. Assign affinity \(\minS\) to all the leaves of \(\hubone\), and \(\maxS\) to every other vertex. Summing over the intermediate vertices, \(\hubone\), and its leaves gives
\begin{align*}
 \scoremean(\scoreset)
 &=\frac{2\pathsize\maxS+(\pathsize+1)\maxS+\pathsize\minS}
         {(\pathsize+1)\maxS+\pathsize\minS}\\
 &=2+\frac{(\pathsize-1)\maxS-\pathsize\minS}{(\pathsize+1)\maxS+\pathsize\minS}
 \longrightarrow 2+\frac{\maxS-\minS}{\maxS+\minS}>2.
\end{align*}
All vertices in \(\scoreset^c\) have the same affinity, so
\[
 \scoremean(\scoreset^c)
 =\frac{(\pathsize+3)\maxS+\pathsize\maxS}{(\pathsize+1)\maxS}
 =2+\frac{1}{\pathsize+1}\longrightarrow 2.
\]
Thus \(\scoremean(\scoreset)>\scoremean(\scoreset^c)\) for all sufficiently large
\(\pathsize\). Lemma~\ref{lem:mean-obstruction} rules out a single-start algorithm.

\emph{(ii)} Fix \(0<\degreepower<1\) and set
\(\structscore(\vertex)=\degree_{\vertex}^{\degreepower}\).
We show that \(\scoremean(\scoreset)>\scoremean(\scoreset^c)\)
for all sufficiently large \(\pathsize\), regardless of the
attribute assignment. For any nonempty
\(\vertexsubset\subseteq\vertices\), writing
\(\degree_{\vertex}^{\degreepower}
=1+(\degree_{\vertex}^{\degreepower}-1)\) in the definition
of \(\scoremean\) gives
\[
 \scoremean(\vertexsubset)
 =1+\frac{\sum_{\vertex\in\vertexsubset}
 \weightS(\vertex)(\degree_{\vertex}^{\degreepower}-1)}
 {\sum_{\vertex\in\vertexsubset}\weightS(\vertex)}.
\]

Each of the \(\pathsize\) intermediate vertices in \(\scoreset\)
has degree two and hence contributes at least
\(\minS(2^{\degreepower}-1)\) to the numerator.
All other contributions are nonnegative. Since
\(|\scoreset|=2\pathsize+1\), the denominator is at most
\((2\pathsize+1)\maxS\). Thus
\[
 \scoremean(\scoreset)\ge
 1+\frac{\pathsize\minS(2^{\degreepower}-1)}
 {(2\pathsize+1)\maxS}.
\]

In \(\scoreset^c\), only the root has degree greater than one.
Since \(\degree_{\rootvertex}=\pathsize+3\) and the
\(\pathsize\) leaves have total affinity at least
\(\pathsize\minS\), we obtain
\begin{align*}
 \scoremean(\scoreset^c)
 &=1+\frac{\weightS(\rootvertex)
 ((\pathsize+3)^{\degreepower}-1)}
 {\sum_{\vertex\in\scoreset^c}\weightS(\vertex)}\\
 &\le 1+\ratioS
 \frac{(\pathsize+3)^{\degreepower}-1}{\pathsize}.
\end{align*}

As \(\pathsize\to\infty\), the lower bound on
\(\scoremean(\scoreset)\) converges to
\(1+(2^{\degreepower}-1)/(2\ratioS)>1\), whereas the upper
bound on \(\scoremean(\scoreset^c)\) converges to one since
\(\degreepower<1\). Neither bound depends on the attribute
assignment. Hence, for all sufficiently large \(\pathsize\),
\[
 \scoremean(\scoreset)>\scoremean(\scoreset^c)
\]
for every attribute assignment. By
Lemma~\ref{lem:mean-obstruction}, no single-start algorithm
from \(\muS\) realizes \(\powerlaw\) on these trees.
\end{proof}

For PageRank attachment, write \(\rankmean\) for \(\scoremean\) with
\(\structscore(\vertex)=\pageat{\vertex}\). Recall \(\ranklower=1-\damping+\damping/\ratioS\)
from \eqref{eq:mean} and set \(\rankupper=1-\damping+\damping\ratioS\).

\begin{proposition}\label{prop:prone}
Fix \(\incomingtype\) and \(0<\damping<1\). A single-start algorithm from \(\muS\)
realizes \eqref{eq:prtarget} on every admissible tree if and only if \(\ratioS=1\).
\end{proposition}
\begin{proof}
If \(\ratioS=1\), then \(\weightS\) is constant and \eqref{eq:A} gives
\(\ranktest(\othervertex,\vertex)=1\) for every starting vertex \(\othervertex\)
and ancestor \(\vertex\) of \(\othervertex\). Thus, \ruleC \ never restarts.

Suppose \(\ratioS>1\). We construct a family of admissible trees \(\branchtree\) \(\branchlength\ge1\), containing a proper descendant subtree \(\witnessset\) such that, for all sufficiently large \(\branchlength\),
\[
 \ranklaw(\witnessset)>\muS(\witnessset).
\]
By Theorem~\ref{thm:transport}, no
single-start algorithm from \(\muS\) can realize \(\ranklaw\)
on these trees. By \eqref{eq:averagecriterion}, it suffices
to show that
\[
 \rankmean(\witnessset)>\rankmean(\vertices).
\]

Give the root \(\rootvertex\) affinity \(\minS\) and construct
two paths
\[
 (\rootvertex,\uppervertex_1,\ldots,\uppervertex_{\branchlength})
 \qquad\text{and}\qquad
 (\rootvertex,\lowervertex_1,\ldots,\lowervertex_{\branchlength}),
\]
with only \(\rootvertex\) in common. For each
\(1\le i\le\branchlength\), assign
\[
 \weightS(\uppervertex_i)=\maxS,
 \qquad
 \weightS(\lowervertex_i)=\minS.
\]
Attach \(\branchlength^2\) leaves of affinity \(\minS\) to \(\uppervertex_{\branchlength}\) and \(\branchlength^4\) leaves of affinity \(\maxS\) to \(\lowervertex_{\branchlength}\). Choose attributes attaining the prescribed affinities and assign arrival labels so that each parent is older than its children. The resulting tree is admissible since every prescribed attribute and attachment has positive probability.

Let \(\witnessset=\descendantset_{\uppervertex_1}\) consist of
the vertices \(\uppervertex_1,\ldots,\uppervertex_{\branchlength}\)
and the \(\branchlength^2\) leaves attached to
\(\uppervertex_{\branchlength}\). Let \(\secondleaves\) denote
the set of \(\branchlength^4\) leaves attached to
\(\lowervertex_{\branchlength}\).
Figure~\ref{fig:rank-tree} illustrates the resulting tree and
the sets \(\witnessset\) and \(\secondleaves\).

The tree has
\(\nvertices=1+2\branchlength+\branchlength^2+\branchlength^4\)
vertices. The numbers of leaves are chosen so that, as
\(\branchlength\to\infty\),
\[
 \frac{\branchlength^2}{|\witnessset|}
 =\frac{\branchlength^2}
 {\branchlength^2+\branchlength}\longrightarrow1,
 \qquad
 \frac{|\secondleaves|}{\nvertices}
 =\frac{\branchlength^4}{\nvertices}\longrightarrow1.
\]
Thus the leaves attached to \(\uppervertex_{\branchlength}\)
account for almost all vertices in \(\witnessset\), while those
attached to \(\lowervertex_{\branchlength}\) account for almost
all vertices in the entire tree.

\begin{figure}[!htbp]
\centering
\begin{tikzpicture}[rank diagram]
  \path[rank boundary]
        (57,4) rectangle (325,77);
  \node[tag,text=treeBlue,font=\normalsize] at (71,63) {$\witnessset$};

  \path[leaf boundary]
        (232,-74) rectangle (325,-3);
  \node[leaf tag] at (289,-14) {$\secondleaves$};

  \node[low,minimum size=15pt,font=\normalsize] (root) at (20,0) {$\rootvertex$};
  \draw[link] (root.145) .. controls (-10,17) and (-10,-17) .. (root.215);
  \node[tag] at (20,-18) {$\minS$};

  \foreach \name/\y/\sitestyle/\leaf/\a/\b/\power in
    {first/38/high/low/\maxS/\minS/2,second/-38/low/high/\minS/\maxS/4}{
    \begin{scope}[shift={(0,\y)}]
      \foreach \i/\x in {1/83,2/115,3/168,4/200}
        \node[\sitestyle] (\name\i) at (\x,0) {};
      \draw[link] (\name1)--(\name2) -- (131,0)
                  (152,0) -- (\name3) -- (\name4);
      \foreach \x in {138,141.5,145} \fill[treeInk] (\x,0) circle (.68pt);
      \node[tag] at (148,16) {$\branchlength$ non-root vertices, affinity $\a$};
      \foreach \j/\offset in {1/24,2/12,3/-12,4/-24}{
        \node[\leaf] (\name leaf\j) at (249,\offset) {};
        \draw[link] (\name4) -- (\name leaf\j);
      }
      \foreach \yy in {-3,0,3} \fill[treeInk] (249,\yy) circle (.66pt);
      \node[tag,align=center] at (289,0)
         {$\branchlength^{\power}$ leaves\\[2pt]affinity $\b$};
    \end{scope}
  }
  \node[tag] at (85,25) {$\uppervertex_1$};
  \node[tag] at (200,25) {$\uppervertex_{\branchlength}$};
  \node[tag] at (85,-51) {$\lowervertex_1$};
  \node[tag] at (200,-51) {$\lowervertex_{\branchlength}$};
  \draw[parent] (first1) -- (root);
  \draw[link] (second1) -- (root);
\end{tikzpicture}
\caption{Illustration of the tree \(\branchtree\) for large \(\branchlength\). Filled and open vertices have affinities
  \(\maxS\) and \(\minS\), respectively. The dashed outline encloses the subtree
  \(\witnessset=\descendantset_{\uppervertex_1}\); the solid outline encloses the
  \(\branchlength^4\) leaves in \(\secondleaves\).}
\label{fig:rank-tree}
\end{figure}
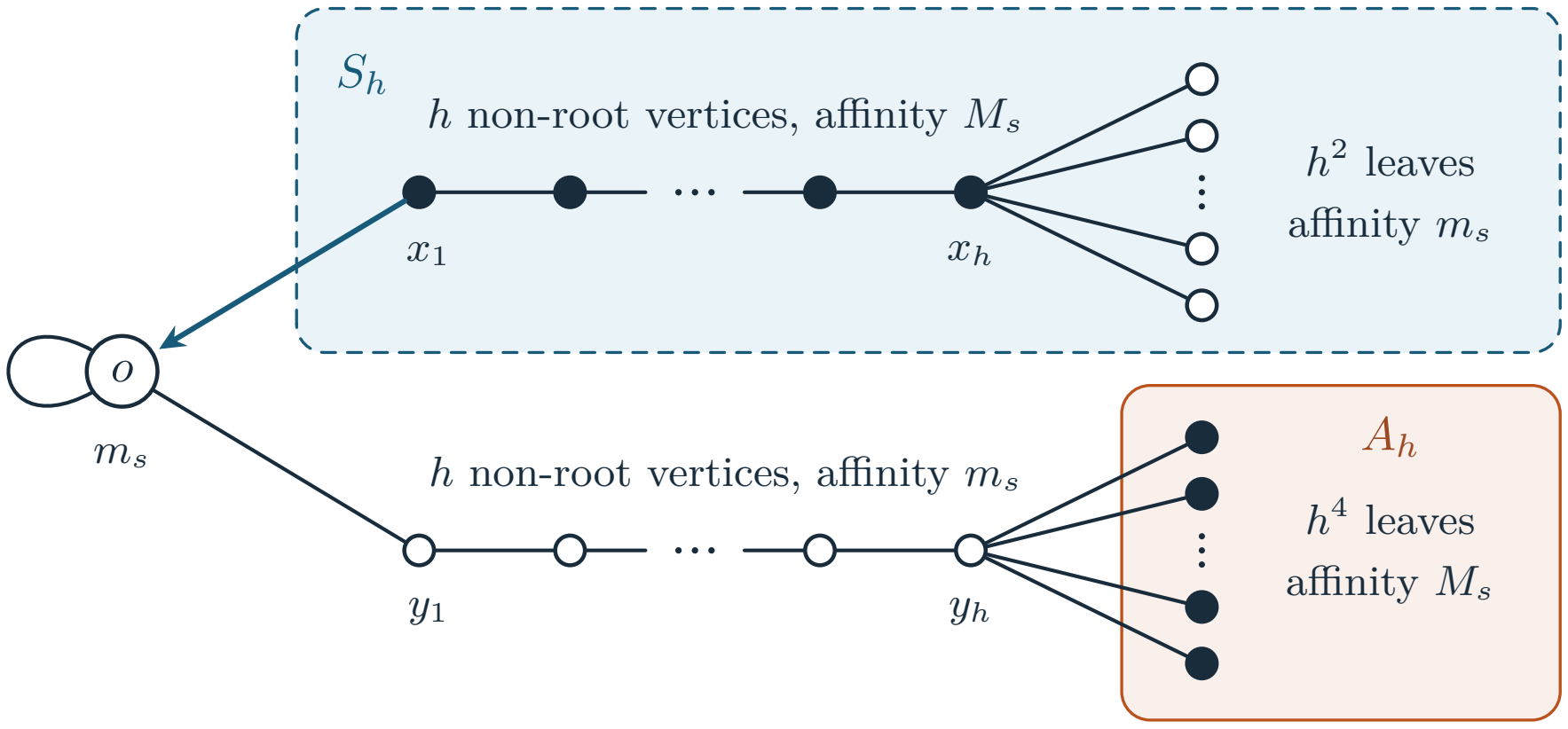

For a leaf \(u\) in either \(S_h\) or \(A_h\), (4.3) gives \(K_c(u,u)=1-c\) and \(K_c(u,o)=c^{h+1}\to 0\) as \(h\to\infty\). The remaining mass \(c-c^{h+1}\) lies on the vertices strictly between \(u\) and \(o\). For \(u\in S_h\), these vertices have affinity \(M_s\) and the leaf has affinity \(m_s\). For \(u\in A_h\), the affinities are reversed. We will show that, as \(\branchlength\to\infty\),
\[
 \nvertices\rankmean(\witnessset)\longrightarrow\rankupper,
 \qquad
 \nvertices\rankmean(\vertices)\longrightarrow\ranklower,
\]
where \(\rankupper>\ranklower\).

On any admissible tree, let \(\scoreset\) be a descendant subtree. For \(\othervertex\in\scoreset\), write
\[
 \walksum{\scoreset}(\othervertex)
 :=\sum_{\vertex\in\scoreset}\walkend(\othervertex,\vertex)\weightS(\vertex).
\]
By (4.3), only vertices on the path from \(u\) to the root of \(S\) contribute to \(F_S(u)\). For \(\vertex\in\scoreset\), \(\descendantset_{\vertex}\subseteq\scoreset\), so \eqref{eq:walk} gives \(\walkend(\othervertex,\vertex)=0\) whenever \(\othervertex\notin\scoreset\). Using \eqref{eq:score} and interchanging the finite sums, we obtain
\begin{align*}
 \nvertices\sum_{\vertex\in\scoreset}\weightS(\vertex)\pageat{\vertex}
 &=\sum_{\vertex\in\scoreset}\weightS(\vertex)
   \sum_{\othervertex\in\scoreset}\walkend(\othervertex,\vertex)\\
 &=\sum_{\othervertex\in\scoreset}\sum_{\vertex\in\scoreset}
   \walkend(\othervertex,\vertex)\weightS(\vertex)
 =\sum_{\othervertex\in\scoreset}\walksum{\scoreset}(\othervertex).
\end{align*}
Dividing by \(\sum_{\vertex\in\scoreset}\weightS(\vertex)\) gives
\begin{equation}\label{eq:prsubtree}
 \nvertices\rankmean(\scoreset)
 =\frac{\displaystyle\sum_{\othervertex\in\scoreset}\walksum{\scoreset}(\othervertex)}
        {\displaystyle\sum_{\vertex\in\scoreset}\weightS(\vertex)}.
\end{equation}
For \(\scoreset=\vertices\), equations~\eqref{eq:score} and~\eqref{eq:prtarget} give
\[
 \sum_{\othervertex\in\vertices}\walksum{\vertices}(\othervertex)
 =\nvertices\sum_{\vertex\in\vertices}\pageat{\vertex}\weightS(\vertex)
 =\nvertices\rankZ.
\]

We first evaluate the affinity-weighted mean PageRank \(\rankmean(\vertexset_n)\) on \(\branchtree\).
For \(\othervertex\in\secondleaves\), the path to the root is
\((\othervertex,\lowervertex_{\branchlength},\ldots,\lowervertex_1,\rootvertex)\), and for any \(1\le\pathindex\le\branchlength\), the ancestor of \(\othervertex\) at distance \(\pathindex\) is \(\lowervertex_{\branchlength+1-\pathindex}\). Recall that \(\haltfactor(\vertex)=1-\damping\) for \(\vertex\ne\rootvertex\) and \(\haltfactor(\rootvertex)=1\). By \eqref{eq:walk},
\begin{align*}
 \walksum{\vertices}(\othervertex)
 &=(1-\damping)\weightS(\othervertex)
  +(1-\damping)\sum_{\pathindex=1}^{\branchlength}
    \damping^{\pathindex}\weightS(\lowervertex_{\branchlength+1-\pathindex})
  +\damping^{\branchlength+1}\weightS(\rootvertex)\\
 &=(1-\damping)\maxS+(1-\damping)\minS\sum_{\pathindex=1}^{\branchlength}\damping^{\pathindex}
   +\damping^{\branchlength+1}\minS\\
 &=(1-\damping)\maxS+(\damping-\damping^{\branchlength+1})\minS
   +\damping^{\branchlength+1}\minS\\
 &=(1-\damping)\maxS+\damping\minS.
\end{align*}
Since each row of \(\walkend\) is a probability distribution, we get that for every \(\othervertex\in\vertices\),
\[
 \minS=\minS\sum_{\vertex\in\vertices}\walkend(\othervertex,\vertex)
 \le\walksum{\vertices}(\othervertex)
 \le\maxS\sum_{\vertex\in\vertices}\walkend(\othervertex,\vertex)=\maxS.
\]
The vertices outside \(\secondleaves\) are the \(\branchlength^2\) leaves attached
to \(\uppervertex_{\branchlength}\), the \(2\branchlength\) non-root vertices of
the two paths, and \(\rootvertex\). Separating their contribution
and dividing by \(\branchlength^4\) gives
\begin{align*}
 0&\le\frac{\nvertices\rankZ}{\branchlength^4}
   -\bigl((1-\damping)\maxS+\damping\minS\bigr)\\
 &=\frac{1}{\branchlength^4}
   \sum_{\othervertex\in\vertices\setminus\secondleaves}\walksum{\vertices}(\othervertex)
 \le\maxS\frac{\branchlength^2+2\branchlength+1}{\branchlength^4}
 \longrightarrow 0.
\end{align*}
The vertices of affinity \(\maxS\) are precisely
\(\uppervertex_1,\ldots,\uppervertex_{\branchlength}\) and the leaves in
\(\secondleaves\). All other vertices have affinity \(\minS\). Hence
\[
 \frac{\totalS}{\branchlength^4}
 =\frac{(\branchlength^4+\branchlength)\maxS+
        (\branchlength^2+\branchlength+1)\minS}{\branchlength^4}
 \longrightarrow \maxS>0.
\]
Taking the quotient and recalling \(\ratioS=\maxS/\minS\), we obtain
\[
 \nvertices\rankmean(\vertices)
 =\frac{\nvertices\rankZ/\branchlength^4}{\totalS/\branchlength^4}
 \longrightarrow\frac{(1-\damping)\maxS+\damping\minS}{\maxS}
 =1-\damping+\frac{\damping}{\ratioS}=\ranklower.
\]

We next evaluate the mean on \(\witnessset\). For a leaf
\(\othervertex\in\witnessset\), the path to the root is
\((\othervertex,\uppervertex_{\branchlength},\ldots,\uppervertex_1,\rootvertex)\).
Since \(\rootvertex\notin\witnessset\), \eqref{eq:walk} gives
\begin{align*}
 \walksum{\witnessset}(\othervertex)
 &=(1-\damping)\weightS(\othervertex)
  +(1-\damping)\sum_{\pathindex=1}^{\branchlength}
    \damping^{\pathindex}\weightS(\uppervertex_{\branchlength+1-\pathindex})\\
 &=(1-\damping)\minS+(1-\damping)\maxS\sum_{\pathindex=1}^{\branchlength}\damping^{\pathindex}\\
 &=(1-\damping)\minS+(\damping-\damping^{\branchlength+1})\maxS.
\end{align*}
For \(1\le i\le\branchlength\),
\[
 0\le\walksum{\witnessset}(\uppervertex_i)
 \le\maxS\sum_{\vertex\in\witnessset}\walkend(\uppervertex_i,\vertex)
 \le\maxS.
\]
Consequently,
\[
 0\le\frac{1}{\branchlength^2}
  \sum_{i=1}^{\branchlength}\walksum{\witnessset}(\uppervertex_i)
 \le\frac{\maxS}{\branchlength}\longrightarrow 0.
\]
Separating the \(\branchlength^2\) leaves from
\(\uppervertex_1,\ldots,\uppervertex_{\branchlength}\) and using
\(0<\damping<1\), we obtain
\begin{align*}
 \frac{1}{\branchlength^2}
 \sum_{\othervertex\in\witnessset}\walksum{\witnessset}(\othervertex)
 &=(1-\damping)\minS+(\damping-\damping^{\branchlength+1})\maxS
 +\frac{1}{\branchlength^2}\sum_{i=1}^{\branchlength}
     \walksum{\witnessset}(\uppervertex_i)\\
 &\longrightarrow (1-\damping)\minS+\damping\maxS.
\end{align*}
The corresponding denominator satisfies
\[
 \frac{1}{\branchlength^2}\sum_{\vertex\in\witnessset}\weightS(\vertex)
 =\frac{\branchlength^2\minS+\branchlength\maxS}{\branchlength^2}
 =\minS+\frac{\maxS}{\branchlength}\longrightarrow\minS>0.
\]
Taking the quotient in \eqref{eq:prsubtree} gives
\[
 \nvertices\rankmean(\witnessset)
 \longrightarrow\frac{(1-\damping)\minS+\damping\maxS}{\minS}
 =1-\damping+\damping\ratioS=\rankupper.
\]
By \eqref{eq:averagecriterion} in Lemma~\ref{lem:mean-obstruction},
\begin{equation}\label{eq:prbranch}
 \frac{\ranklaw(\witnessset)}{\muS(\witnessset)}
 =\frac{\nvertices\rankmean(\witnessset)}{\nvertices\rankmean(\vertices)}
 \longrightarrow\frac{\rankupper}{\ranklower}>1 .
\end{equation}
The strict inequality follows from \(\ranklower>0\) and
\(\rankupper-\ranklower=\damping(\ratioS-\ratioS^{-1})>0\).
Thus \(\ranklaw(\witnessset)>\muS(\witnessset)\) for all sufficiently large
\(\branchlength\). By Theorem~\ref{thm:transport}, no single-start algorithm can
realize \(\ranklaw\) on these trees.
\end{proof}

\keepprsharpness
The trees in Proposition~\ref{prop:prone} also show that the following bound on the
minimum expected number of draws for PageRank attachment is sharp.

\begin{corollary}\label{cor:prfree}
Fix \(\incomingtype\) and \(0<\damping<1\). For an admissible tree \(\tree\),
let \(\optimalPR(\tree)\) denote the minimum expected number of draws among all redirection algorithms that realize the PageRank attachment law~\eqref{eq:prtarget} starting from \(\muS\). Over all finite admissible trees,
\begin{equation}\label{eq:prbest}
 \sup_{\tree}\optimalPR(\tree)
 =\frac{\rankupper}{\ranklower}
 =\frac{1-\damping+\damping\ratioS}{1-\damping+\damping/\ratioS}.
\end{equation}
\end{corollary}
\begin{proof}
By Corollary~\ref{cor:optimal} and Lemma~\ref{lem:mean-obstruction},
\[
 \optimalPR(\tree)
 =\max_{\vertex\in\vertices}
   \frac{\rankmean(\descendantset_{\vertex})}{\rankmean(\vertices)}.
\]
Recall \(\walksum{\scoreset}\) from the proof of Proposition~\ref{prop:prone}. For \(u\ne o\), (4.3) gives \(K_c(u,u)=1-c\), and the remaining mass \(c\) is supported on the strict ancestors of \(u\). Hence
\[
 (1-\damping)\weightS(\othervertex)+\damping\minS
 \le\walksum{\vertices}(\othervertex)
 \le(1-\damping)\weightS(\othervertex)+\damping\maxS.
\]
These bounds also hold at the root, where
\(\walksum{\vertices}(\rootvertex)=\weightS(\rootvertex)\).
Since \(\weightS(\othervertex)/\ratioS\le\minS\) and
\(\maxS\le\ratioS\weightS(\othervertex)\), we obtain
\[
 \ranklower\weightS(\othervertex)\le\walksum{\vertices}(\othervertex)
 \le\rankupper\weightS(\othervertex).
\]
For any descendant subtree \(\scoreset\) and \(\othervertex\in\scoreset\), \(\walksum{\scoreset}(\othervertex)\le\walksum{\vertices}(\othervertex)\) by nonnegativity. Summing the upper bound over \(\scoreset\) and the lower bound over \(\vertices\), we obtain from \eqref{eq:prsubtree}
\[
 \nvertices\rankmean(\scoreset)\le\rankupper,\qquad
 \nvertices\rankmean(\vertices)\ge\ranklower.
\]
Thus \(\optimalPR(\tree)\le\rankupper/\ranklower\).

If \(\ratioS=1\), one draw suffices by Proposition~\ref{prop:prone}, and the bound equals one. If \(\ratioS>1\), the trees \(\branchtree\) in that proof satisfy
\[
 \frac{\ranklaw(\witnessset)}{\muS(\witnessset)}
 \le\optimalPR(\branchtree)\le\frac{\rankupper}{\ranklower}.
\]
The left-hand side tends to \(\rankupper/\ranklower\) by \eqref{eq:prbranch},
proving \eqref{eq:prbest}.
\end{proof}

\section{Numerical experiments}\label{sec:numerics}
We checked our implementations of Algorithms~\ref{alg:power} and~\ref{alg:rank} by comparing attachment frequencies and sampling costs with their theoretical predictions. The expected numbers of draws refer to these particular algorithms and may exceed the minimum in Corollary~\ref{cor:optimal}. We used two attributes with distribution and affinity kernel
\[
 \typelaw=(1/2,1/2),\qquad
 \kernel=\begin{pmatrix}2&1\\1&2\end{pmatrix}.
\]
We used \(\degreepower=1/2,1\) for degree-based attachment. For PageRank attachment, we compared \(\damping=0.35\) with the conventional choice \(\damping=0.85\)~\cite{volkovich2008extremal,volkovich2009ranking}. These choices of the damping factors lie on either side of the condensation threshold \(\damping=1/2\) for homogeneous PageRank attachment that was identified in~\cite{banerjee2024coevolving}.

\subsection{Simulation design}
For each of the four parameter values, we grew ten independent trees using the corresponding redirection algorithm, with the parameter held fixed throughout growth. Each tree was grown to \(\nedges=10^5\), giving \(\nvertices=100\,001\) vertices including the root. Following the methodology of~\cite{gabel2013sublinear}, we then held each tree fixed. For each incoming attribute \(\incomingtype\in\{1,2\}\), we recorded the accepted vertex in \(\numtargets=10^8\) independent runs on the fixed tree using our redirection algorithm. Conditional on the realized trees, the samples corresponding to different trees and incoming attributes were generated independently. We counted draws \(\trialcount\) and parent moves \(\movecount\) over all trials for each attachment.

For a fixed tree and \(\incomingtype\), write \(\routingtarget\) for \(\powerlaw\) or \(\ranklaw\), as appropriate. Since typical PageRank scores are small for large \(\nvertices\), we used the scaled scores \(\nvertices\pageat{\vertex}\) for \(\ranklaw\).

Let \(\acceptcount_{\vertex}\) be the number of runs in which the algorithm accepted \(\vertex\). Under independent sampling from \(\routingtarget\), the observed attachment frequency
\(\acceptcount_{\vertex}/\numtargets\) has expectation \(\routingtarget(\vertex)\). We also compare the observed total variation distance \(\tvstat\) with its conditional expectation \(\tvbaseline\) under that law:
\[
 \tvstat=\frac12\sum_{\vertex\in\vertices}
 \left|\frac{\acceptcount_{\vertex}}{\numtargets}-\routingtarget(\vertex)\right|,
 \qquad
 \tvbaseline=\frac{1}{2\numtargets}\sum_{\vertex\in\vertices}
 \expectation\left|\refcount_{\vertex}-\numtargets\routingtarget(\vertex)\right|,
\]
where \(\refcount_{\vertex}\sim\operatorname{Bin}(\numtargets,\routingtarget(\vertex))\)
is the reference count for \(\vertex\).

\begin{figure}[!htbp]
\centering
\includegraphics[width=.78\linewidth]{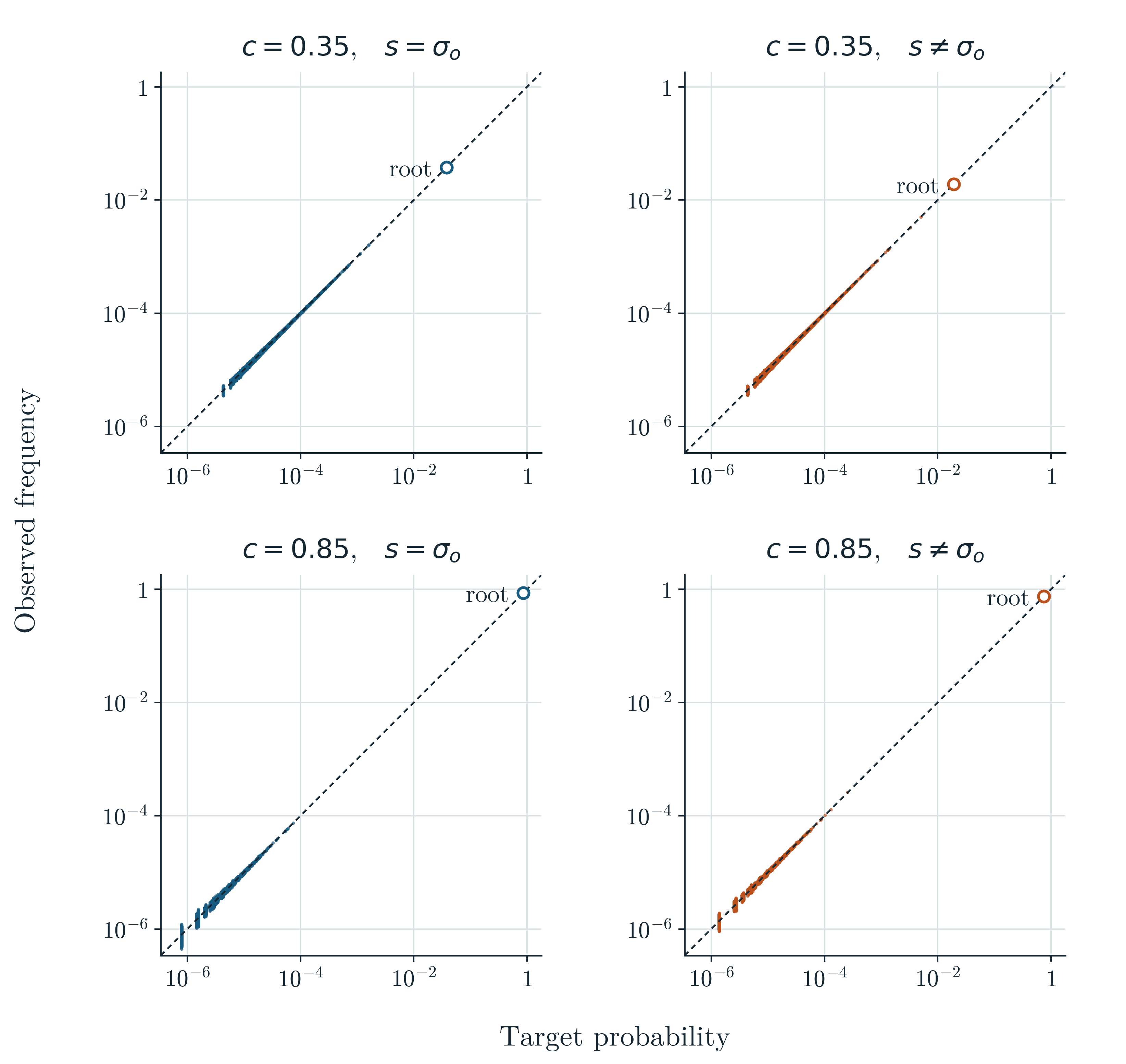}
\caption{PageRank attachment on the first tree for each \(\damping\). Each point represents a vertex; some points coincide. Circles mark roots. The dashed line indicates equality on logarithmic axes.}
\label{fig:rankfreq}
\end{figure}

For each parameter value, Tables~\ref{tab:degree} and~\ref{tab:pagerank} report results separately for \(\incomingtype=\vertextype_{\rootvertex}\) and \(\incomingtype\ne\vertextype_{\rootvertex}\).
Figures~\ref{fig:experiments} and~\ref{fig:rankfreq} compare the observed attachment frequencies with the corresponding target probabilities on the first tree generated for each parameter value. Figure~\ref{fig:experiments} plots \(\incomingtype=\vertextype_{\rootvertex}\) only, whereas Figure~\ref{fig:rankfreq} displays the plots for both incoming attributes. We computed \(\tvstat\) and \(\tvbaseline\) separately on each tree, denote their averages over the ten trees by \(\tvmean\) and \(\tvrefmean\), respectively, and set \(\tvgap=|\tvmean-\tvrefmean|\).

Conditional on these trees, the \(10\numtargets\) targets are independent under the respective target laws. Changing one observation changes \(\tvstat\) by at most \(1/\numtargets\) on that tree and \(\tvmean\) by at most \(1/(10\numtargets)\). Applying McDiarmid's inequality as in~\cite[Eq.~(17)]{berend2013sharp} for any \(0 < \tailprob < 1\) gives
\[
 \prob\!\left(\tvgap\le
 \sqrt{\frac{\log(2/\tailprob)}{20\numtargets}}\right)\ge 1-\tailprob.
\]
We chose \(\tailprob=0.05\) to obtain a probability of at least \(95\%\) for each row. With \(\numtargets=10^8\), the threshold is \(\sqrt{\log(40)/(20\numtargets)} < 4.30\times10^{-5}\).

For \(X\in\{\trialcount,\movecount\}\), the theoretical column reports the average of the ten conditional expectations \(\condmean X\). The empirical column reports the average of the ten sample means of \(X\)
per attachment.

\Needspace{16\baselineskip}
\subsection{Degree-based attachment}
\begin{figure}[!htbp]
\centering
\includegraphics[width=.90\linewidth]{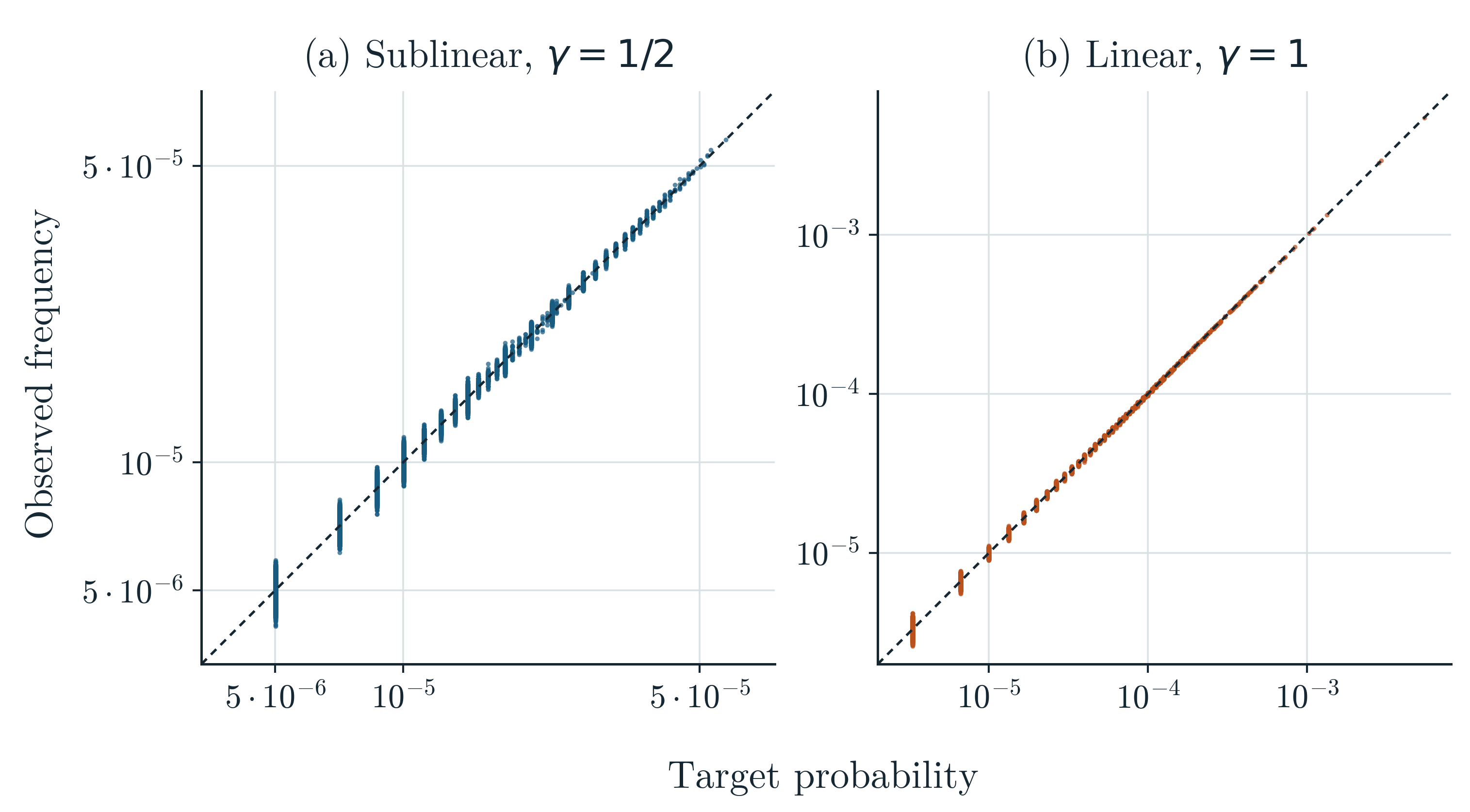}
\caption{Degree-based attachment on the first tree for each exponent,
\(\incomingtype=\vertextype_{\rootvertex}\). Each point is a vertex.
The axes are logarithmic; the dashed line indicates equality.}
\label{fig:experiments}
\end{figure}

For both sublinear and linear attachment, the observed attachment frequencies closely followed the corresponding target probabilities, as illustrated in Figure~\ref{fig:experiments}. The observed total variation distances were close to their conditional expectations under independent sampling from the target law. The empirical averages of the numbers of draws and parent moves per attachment also agreed closely with their theoretical predictions, with both quantities being larger for linear attachment (Table~\ref{tab:degree}).

\begin{table}[!htbp]
\centering
\caption{Degree-based attachment. For each exponent both rows report
averages over the same ten trees. The theoretical costs per attachment
follow from \eqref{eq:cost} and~\eqref{eq:movecost}.}
\label{tab:degree}
\numericaltable
\begin{tabular}{@{}cc rr rr rr@{}}
\numericalheader{\degreepower}
\(1/2\) & \(\incomingtype=\vertextype_{\rootvertex}\) & 0.012263 & 0.012271 & 1.37736 & 1.37736 & 0.62405 & 0.62406 \\
 & \(\incomingtype\ne\vertextype_{\rootvertex}\) & 0.012264 & 0.012258 & 1.37769 & 1.37768 & 0.62420 & 0.62418 \\
\addlinespace[3pt]
\(1\) & \(\incomingtype=\vertextype_{\rootvertex}\) & 0.011265 & 0.011261 & 1.49914 & 1.49913 & 0.99941 & 0.99940 \\
 & \(\incomingtype\ne\vertextype_{\rootvertex}\) & 0.011272 & 0.011287 & 1.50087 & 1.50087 & 1.00057 & 1.00057 \\
\bottomrule
\end{tabular}
\end{table}

In all four cases, \(\tvgap<1.52\times10^{-5}\).
For \(\degreepower=1/2\), the empirical averages were about \(1.38\)
draws and \(0.624\) parent moves per attachment. For \(\degreepower=1\),
they rose to about \(1.50\) and \(1.00\), respectively.

\subsection{PageRank attachment}

For PageRank attachment, the attribute of the incoming vertex had an impact on the sampling costs. On every tree, the sample means of \(\trialcount\) and \(\movecount\) were larger when the incoming attribute differed from that of the root. As shown in Table~\ref{tab:pagerank}, the differences in empirical averages increased from \(0.033\) draws and \(0.020\) parent moves per attachment at \(\damping=0.35\) to \(1.176\) draws and \(1.270\) parent moves at \(\damping=0.85\). In all four cases, \(\tvgap<1.21\times10^{-5}\).

\begin{table}[!htbp]
\centering
\caption{PageRank attachment. For each damping factor both rows
report averages over the same ten trees. The theoretical costs per attachment
follow from \eqref{eq:prcost} and~\eqref{eq:prmoves}.}
\label{tab:pagerank}
\numericaltable
\begin{tabular}{@{}cc rr rr rr@{}}
\numericalheader{\damping}
\(0.35\) & \(\incomingtype=\vertextype_{\rootvertex}\) & 0.011613 & 0.011625 & 1.98382 & 1.98382 & 1.04180 & 1.04179 \\
 & \(\incomingtype\ne\vertextype_{\rootvertex}\) & 0.011706 & 0.011709 & 2.01645 & 2.01637 & 1.06177 & 1.06175 \\
\addlinespace[3pt]
\(0.85\) & \(\incomingtype=\vertextype_{\rootvertex}\) & 0.004589 & 0.004594 & 1.57228 & 1.57226 & 1.57718 & 1.57713 \\
 & \(\incomingtype\ne\vertextype_{\rootvertex}\) & 0.006080 & 0.006074 & 2.74776 & 2.74777 & 2.84684 & 2.84685 \\
\bottomrule
\end{tabular}
\end{table}

As \(\damping\) increased from \(0.35\) to \(0.85\), the average vertex depth fell from \(6.23\) to \(1.24\), while the fraction of non-root vertices attached directly to the root rose from \(2.96\%\) to \(80.54\%\) on average. For homogeneous PageRank attachment, this fraction tends to zero for \(\damping<1/2\) and converges in probability to a positive constant for \(\damping>1/2\)~\cite{banerjee2024coevolving}. Our observations are consistent with this condensation phenomenon but do not establish a threshold for the heterogeneous model.

The concentration of vertices near the root helps explain the greater sensitivity of the sampling costs to the incoming attribute at \(\damping=0.85\). For each simulated tree, we calculated the probability of reaching the root in a single trial and the conditional probability of accepting it upon reaching it. The former averaged about \(82\%\) for either incoming attribute at \(\damping=0.85\), compared with less
than \(3\%\) at \(\damping=0.35\). At \(\damping=0.85\), the conditional acceptance probability averaged \(66.4\%\) for \(\incomingtype=\vertextype_{\rootvertex}\) and \(33.5\%\) for \(\incomingtype\ne\vertextype_{\rootvertex}\). Consequently, when the attributes differed, more frequent rejections at the root led to additional draws and parent moves.

\section*{Acknowledgments}
This work was supported by the National Natural Science Foundation of China (Grant No. 12595284).

\section*{Statement on AI use}
GPT-6.2 and GPT-6.3 Astra was used in some parts of this project. GPT assisted in refining the counter-examples in Section~\ref{sec:obstructions} and generating the corresponding illustrations, and assisted with literature review to identify potentially missing citations. GPT was also used to write the code for the simulations used in Section~\ref{sec:numerics}. In the final stages of the project, GPT was used for general feedback on improving the writing and presentation. The author takes full responsibility for the content of this paper. 

\bibliography{bibliography}

@article{barabasi1999emergence,
  author    = {Barabási, Albert-László and Albert, Réka},
  title     = {Emergence of scaling in random networks},
  journal   = {Science},
  volume    = {286},
  number    = {5439},
  pages     = {509--512},
  year      = {1999},
  publisher = {American Association for the Advancement of Science},
  doi       = {10.1126/science.286.5439.509},
  eprint    = {cond-mat/9910332},
  archivePrefix = {arXiv}
}

@article{jordan2013geometric,
  author    = {Jordan, Jonathan},
  title     = {Geometric preferential attachment in non-uniform metric spaces},
  journal   = {Electronic Journal of Probability},
  volume    = {18},
  number    = {8},
  eid       = {8},
  pages     = {1--15},
  year      = {2013},
  publisher = {Institute of Mathematical Statistics and Bernoulli Society},
  doi       = {10.1214/EJP.v18-2271},
  eprint    = {1208.4938},
  archivePrefix = {arXiv}
}

@article{hajek2019community,
  author    = {Hajek, Bruce and Sankagiri, Suryanarayana},
  title     = {Community recovery in a preferential attachment graph},
  journal   = {IEEE Transactions on Information Theory},
  volume    = {65},
  number    = {11},
  pages     = {6853--6874},
  year      = {2019},
  publisher = {IEEE},
  doi       = {10.1109/TIT.2019.2927624},
  eprint    = {1801.06818},
  archivePrefix = {arXiv},
  primaryClass = {stat.ML}
}

@article{antunes2026attribute,
  author    = {Antunes, Nelson and Banerjee, Sayan and Bhamidi, Shankar and Pipiras, Vladas},
  title     = {Attribute network models, stochastic approximation and network sampling},
  journal   = {The Annals of Applied Probability},
  volume    = {36},
  number    = {1},
  pages     = {652--702},
  year      = {2026},
  publisher = {Institute of Mathematical Statistics},
  doi       = {10.1214/25-AAP2243},
  eprint    = {2304.08565},
  archivePrefix = {arXiv},
  primaryClass = {math.PR}
}

@article{krapivsky2000connectivity,
  author    = {Krapivsky, P. L. and Redner, S. and Leyvraz, F.},
  title     = {Connectivity of growing random networks},
  journal   = {Physical Review Letters},
  volume    = {85},
  number    = {21},
  pages     = {4629--4632},
  year      = {2000},
  publisher = {American Physical Society},
  doi       = {10.1103/PhysRevLett.85.4629},
  eprint    = {cond-mat/0005139},
  archivePrefix = {arXiv}
}

@misc{benhamou2026sublinear,
  author    = {Ben-Hamou, Anna and Broutin, Nicolas and Cazaux, Camille},
  title     = {Sublinear multi-type preferential attachment},
  year      = {2026},
  eprint    = {2611.06904},
  archivePrefix = {arXiv},
  howpublished = {arXiv:2611.06904},
  url       = {https://arxiv.org/abs/2611.06904}
}

@inproceedings{allendorf2023parallel,
  author    = {Allendorf, Daniel and Meyer, Ulrich and Penschuck, Manuel and Tran, Hung},
  title     = {Parallel and {I/O}-efficient algorithms for non-linear preferential attachment},
  booktitle = {2023 Proceedings of the Symposium on Algorithm Engineering and Experiments (ALENEX)},
  pages     = {65--76},
  year      = {2023},
  publisher = {Society for Industrial and Applied Mathematics},
  doi       = {10.1137/1.9781611977561.ch6},
  eprint    = {2211.06884},
  archivePrefix = {arXiv},
  primaryClass = {cs.DS}
}

@inproceedings{avin2015homophily,
  author    = {Avin, Chen and Keller, Barbara and Lotker, Zvi and Mathieu, Claire and Peleg, David and Pignolet, Yvonne-Anne},
  title     = {Homophily and the glass ceiling effect in social networks},
  booktitle = {Proceedings of the 2015 Conference on Innovations in Theoretical Computer Science},
  pages     = {41--50},
  year      = {2015},
  publisher = {Association for Computing Machinery},
  doi       = {10.1145/2688073.2688097}
}

@article{banerjee2024coevolving,
  author    = {Banerjee, Sayan and Bhamidi, Shankar and Huang, Xiangying},
  title     = {Co-evolving dynamic networks},
  journal   = {Probability Theory and Related Fields},
  volume    = {189},
  number    = {1--2},
  pages     = {369--445},
  year      = {2024},
  publisher = {Springer},
  doi       = {10.1007/s00440-024-01274-4},
  eprint    = {2203.11877},
  archivePrefix = {arXiv},
  primaryClass = {math.PR}
}

@article{berend2013sharp,
  author    = {Berend, Daniel and Kontorovich, Aryeh},
  title     = {A sharp estimate of the binomial mean absolute deviation with applications},
  journal   = {Statistics \& Probability Letters},
  volume    = {83},
  number    = {4},
  pages     = {1254--1259},
  year      = {2013},
  publisher = {Elsevier},
  doi       = {10.1016/j.spl.2013.01.023}
}

@inproceedings{chebolu2008pagerank,
  author    = {Chebolu, Prasad and Melsted, Páll},
  title     = {{PageRank} and the random surfer model},
  booktitle = {Proceedings of the Nineteenth Annual ACM--SIAM Symposium on Discrete Algorithms},
  pages     = {1010--1018},
  year      = {2008},
  publisher = {Society for Industrial and Applied Mathematics},
  url       = {https://www.math.cmu.edu/users/pmelsted/papers/pagerank.pdf}
}

@article{gabel2013highly,
  author    = {Gabel, Alan and Krapivsky, P. L. and Redner, S.},
  title     = {Highly dispersed networks by enhanced redirection},
  journal   = {Physical Review E},
  volume    = {88},
  number    = {5},
  pages     = {050802(R)},
  year      = {2013},
  publisher = {American Physical Society},
  doi       = {10.1103/PhysRevE.88.050802},
  eprint    = {1307.3768},
  archivePrefix = {arXiv},
  primaryClass = {cond-mat.stat-mech}
}

@article{gabel2013sublinear,
  author    = {Gabel, Alan and Redner, S.},
  title     = {Sublinear but never superlinear preferential attachment by local network growth},
  journal   = {Journal of Statistical Mechanics: Theory and Experiment},
  volume    = {2013},
  number    = {02},
  pages     = {P02043},
  year      = {2013},
  publisher = {IOP Publishing},
  doi       = {10.1088/1742-5468/2013/02/P02043},
  eprint    = {1212.0518},
  archivePrefix = {arXiv},
  primaryClass = {cond-mat.stat-mech}
}

@article{gabrielli2019stochastic,
  author    = {Gabrielli, Davide and Minelli, Ida Germana},
  title     = {Stochastic monotonicity from an {Eulerian} viewpoint},
  journal   = {Brazilian Journal of Probability and Statistics},
  volume    = {33},
  number    = {3},
  pages     = {558--585},
  year      = {2019},
  publisher = {Brazilian Statistical Association},
  doi       = {10.1214/18-BJPS403},
  eprint    = {1403.3855},
  archivePrefix = {arXiv},
  primaryClass = {math.PR}
}

@article{karimi2018homophily,
  author    = {Karimi, Fariba and Génois, Mathieu and Wagner, Claudia and Singer, Philipp and Strohmaier, Markus},
  title     = {Homophily influences ranking of minorities in social networks},
  journal   = {Scientific Reports},
  volume    = {8},
  number    = {1},
  pages     = {11077},
  year      = {2018},
  publisher = {Nature Portfolio},
  doi       = {10.1038/s41598-018-29405-7},
  eprint    = {1702.00150},
  archivePrefix = {arXiv},
  primaryClass = {physics.soc-ph}
}

@article{krapivsky2001organization,
  author    = {Krapivsky, P. L. and Redner, S.},
  title     = {Organization of growing random networks},
  journal   = {Physical Review E},
  volume    = {63},
  number    = {6},
  pages     = {066123},
  year      = {2001},
  publisher = {American Physical Society},
  doi       = {10.1103/PhysRevE.63.066123},
  eprint    = {cond-mat/0011094},
  archivePrefix = {arXiv},
  primaryClass = {cond-mat.stat-mech}
}

@article{krapivsky2024magic,
  author    = {Krapivsky, P. L. and Redner, S.},
  title     = {The magic of networks grown by redirection},
  journal   = {Indian Journal of Physics},
  volume    = {98},
  number    = {11},
  pages     = {3777--3787},
  year      = {2024},
  publisher = {Springer},
  doi       = {10.1007/s12648-023-02874-x},
  eprint    = {2305.10628},
  archivePrefix = {arXiv},
  primaryClass = {physics.soc-ph}
}

@article{strassen1965existence,
  author    = {Strassen, Volker},
  title     = {The existence of probability measures with given marginals},
  journal   = {The Annals of Mathematical Statistics},
  volume    = {36},
  number    = {2},
  pages     = {423--439},
  year      = {1965},
  publisher = {Institute of Mathematical Statistics},
  doi       = {10.1214/aoms/1177700153}
}

@phdthesis{volkovich2009ranking,
  author    = {Volkovich, Yana},
  title     = {Stochastic analysis of web page ranking},
  school    = {University of Twente},
  year      = {2009},
  doi       = {10.3990/1.9789036528238}
}

@inproceedings{volkovich2008extremal,
  author    = {Volkovich, Yana and Litvak, Nelly and Zwart, Bert},
  title     = {Measuring extremal dependencies in web graphs},
  booktitle = {Proceedings of the 17th International Conference on World Wide Web},
  pages     = {1113--1114},
  year      = {2008},
  publisher = {Association for Computing Machinery},
  doi       = {10.1145/1367497.1367682}
}

@article{ergun2002growing,
  author    = {Erg{\"u}n, G. and Rodgers, G. J.},
  title     = {Growing random networks with fitness},
  journal   = {Physica A: Statistical Mechanics and its Applications},
  volume    = {303},
  number    = {1--2},
  pages     = {261--272},
  year      = {2002},
  publisher = {Elsevier},
  doi       = {10.1016/S0378-4371(01)00408-3},
  eprint    = {cond-mat/0103423},
  archivePrefix = {arXiv},
  primaryClass = {cond-mat.stat-mech}
}

@article{bollobas2001degree,
  author    = {Bollobás, Béla and Riordan, Oliver and Spencer, Joel and Tusnády, Gábor},
  title     = {The degree sequence of a scale-free random graph process},
  journal   = {Random Structures \& Algorithms},
  volume    = {18},
  number    = {3},
  pages     = {279--290},
  year      = {2001},
  publisher = {Wiley},
  doi       = {10.1002/rsa.1009}
}

@article{bianconi2001competition,
  author    = {Bianconi, Ginestra and Barabási, Albert-László},
  title     = {Competition and multiscaling in evolving networks},
  journal   = {Europhysics Letters},
  volume    = {54},
  number    = {4},
  pages     = {436--442},
  year      = {2001},
  doi       = {10.1209/epl/i2001-00260-6}
}

@article{santiago2008extended,
  author    = {Santiago, A. and Benito, R. M.},
  title     = {An extended formalism for preferential attachment in heterogeneous complex networks},
  journal   = {EPL},
  volume    = {82},
  number    = {5},
  pages     = {58004},
  year      = {2008},
  doi       = {10.1209/0295-5075/82/58004},
  eprint    = {0710.5281},
  archivePrefix = {arXiv}
}

@misc{borgs2026pagerank,
  author    = {Borgs, Christian and Henning, Florian and van der Hofstad, Remco and Litvak, Nelly},
  title     = {Power-law hypothesis and (un)fairness of {PageRank} on undirected multi-type {PAMs}},
  howpublished = {\href{https://arxiv.org/abs/2606.19583}{arXiv:2606.19583}},
  year      = {2026},
  eprint    = {2606.19583},
  archivePrefix = {arXiv},
  primaryClass = {math.PR},
  url       = {https://arxiv.org/abs/2606.19583}
}

@article{addarioberry2026friend,
  author    = {Addario-Berry, Louigi and Briend, Simon and Devroye, Luc and Donderwinkel, Serte and Kerriou, Céline and Lugosi, Gábor},
  title     = {Random friend trees},
  journal   = {Random Structures \& Algorithms},
  volume    = {69},
  number    = {1},
  pages     = {e70082},
  year      = {2026},
  publisher = {Wiley},
  doi       = {10.1002/rsa.70082},
  eprint    = {2403.20185},
  archivePrefix = {arXiv},
  primaryClass = {math.PR}
}

@article{hartle2026anomalous,
  author    = {Hartle, Harrison and Krapivsky, P. L. and Redner, S. and Zhang, Yuanzhao},
  title     = {Anomalous scaling in redirection networks},
  journal   = {Physical Review E},
  volume    = {114},
  number    = {3},
  pages     = {034314},
  year      = {2026},
  publisher = {American Physical Society},
  doi       = {10.1103/9lmp-pydp},
  eprint    = {2604.01540},
  archivePrefix = {arXiv},
  primaryClass = {cond-mat.stat-mech}
}

@article{mcpherson2001birds,
  author    = {McPherson, Miller and Smith-Lovin, Lynn and Cook, James M.},
  title     = {Birds of a feather: {Homophily} in social networks},
  journal   = {Annual Review of Sociology},
  volume    = {27},
  pages     = {415--444},
  year      = {2001},
  doi       = {10.1146/annurev.soc.27.1.415}
}

@article{marmaros2006friendships,
  author    = {Marmaros, David and Sacerdote, Bruce},
  title     = {How do friendships form?},
  journal   = {The Quarterly Journal of Economics},
  volume    = {121},
  number    = {1},
  pages     = {79--119},
  year      = {2006},
  doi       = {10.1093/qje/121.1.79}
}

@article{kossinets2009origins,
  author    = {Kossinets, Gueorgi and Watts, Duncan J.},
  title     = {Origins of homophily in an evolving social network},
  journal   = {American Journal of Sociology},
  volume    = {115},
  number    = {2},
  pages     = {405--450},
  year      = {2009},
  doi       = {10.1086/599247}
}
\end{document}